\documentclass[3p,twocolumn,times,preprint,authoryear]{elsarticle} 

\usepackage{amsmath,amssymb,amsthm,mathtools}
\usepackage{geometry}
\usepackage{graphicx}
\usepackage{dsfont}
\usepackage{enumitem}
\usepackage{empheq}
\usepackage[colorlinks=true, linkcolor=blue, citecolor=blue, urlcolor=blue, linktoc=page]{hyperref}
\makeatletter
\providecommand{\NAT@force@numbers}{}
\makeatother
\usepackage{orcidlink}
\usepackage{booktabs}
\usepackage{url}
\usepackage{microtype} 
\usepackage{array}
\newcolumntype{L}[1]{>{\raggedright\arraybackslash}p{#1}}

\makeatletter
\def\ps@pprintTitle{%
  \let\@oddhead\@empty
  \let\@evenhead\@empty
  \def\@oddfoot{\hfill\thepage\hfill}%
  \let\@evenfoot\@oddfoot}
\makeatother

\begin{document}

\begin{frontmatter}  

\title{The Mathematics of Sponsored Savings Schemes: \\Quasi-Logistic Dynamics and Solvency Conditions}

\author{Bernhard R. Parodi~\orcidlink{0009-0000-9094-0407}} 
\affiliation{
	organization={GIBZ Gewerblich-industrielles Bildungszentrum~Zug},
          addressline={Baarerstrasse~100},
          postcode={CH-6301},
          city={Zug},
          country={Switzerland\\ 21 September 2026; revised 27 December 2026}
}
\ead{bernhard.parodi@gibz.ch}

\begin{abstract}
A sponsor pays an evolving but bounded group of savers a premium over the market return, and so loses money on every deposit. How can every saver be paid in full and the sponsor still prosper? In our model, cumulative entries follow a logistic law and each cohort leaves after a fixed time. The active population is a logistic inflow minus its delayed copy, a hump-shaped, quasi-logistic trajectory. We derive explicit solutions for population and capital in discrete time and, through Gauss hypergeometric functions, in continuous time, prove that the former converge to the latter, and obtain peak and stopping times. For any recruitment path, logistic or not, the outcome follows from comparing own initial capital with the present value of the spread between payout rate and market return on active deposits. This gives a full-funding rule, at its simplest a fixed amount per participant covering any uptake, and capital thresholds for three outcomes: the sponsor's capital grows, shrinks without a missed payment, or is exhausted, the last as in a Ponzi scheme, where new deposits at first hide the shortfall. With enough own initial capital, every saver is paid and time does the rest: the bounded group limits the cost, while the capital keeps earning and eventually exceeds its initial value, though not its value without the premium. With a fixed premium, full funding also covers varying non-negative market returns. Similar rules govern repeated and perpetual programmes. A sponsored savings design illustrates the conditions; existing arrangements fit only partly.
\end{abstract}

\newtheorem{proposition}{Proposition}
\newtheorem{theorem}{Theorem}
\newtheorem{corollary}{Corollary}

\begin{keyword}
Quasi-logistic growth \sep Cohort investment model \sep Delayed
redemption \sep Solvency \sep Sponsored savings \sep Ponzi schemes \JEL C61 \sep C63 \sep D64 \sep G11 \sep G51
\end{keyword}

\end{frontmatter} 

\section{Introduction}
\label{sec:introduction}

\subsection{Background and contributions}
\label{sec:background-contributions}

Consider a sponsor who pays the members of a bounded group a fixed
return above the market rate -- for instance an employer, a foundation
or a cooperative that offers a savings plan with a fixed lock-up period.
The sponsor thereby loses money on every deposit in favour of the
participants, a philanthropic transfer whose cost has to be known in
advance. This paper asks how much own capital it
takes to pay every participant in full, and how the sponsor can
nevertheless prosper, that is, see this capital grow beyond its initial
amount, although it always stays below what it would have been in the
market alone. Answering
these questions requires the capital path of a pool in which new members
join over time, active members receive periodic payments, and each
cohort redeems its principal after a fixed holding period. The same
cash-flow structure is better known from a very different context:
Ponzi and pyramid schemes continue to generate large investor losses and remain a
standing concern for financial regulators and law enforcement
\citep{barlevy2025ponzi,BoylePeng2025}, and a common diagnostic shortcut
is to compare the promised payout rate with the prevailing market
return: a payout rate exceeding the achievable market return is often
treated as prima facie evidence of unsustainability. This comparison,
however, is incomplete: it tells whether own capital is needed, but not
how much, nor when a shortfall would appear. Cash flows in such
arrangements are generated by the interaction of participant
recruitment, fixed holding periods, and delayed redemption, all
evolving jointly in time. Parts of this cash-flow structure -- new
participants whose contributions help finance payments owed to earlier
participants, subject to a market return and a bounded pool of
potential entrants -- also arise in other legitimate settings, such
as rotating savings and credit associations and funds with lock-ups
(Section~\ref{sec:applications} works out a sponsored savings design
and states for such settings how far the model applies). In all of these, capital
accumulation is driven jointly by participant turnover and by the
timing of contractual payments: new entrants supply capital, active
participants receive periodic returns, and cohorts eventually redeem
their principal after a predetermined holding period. Because entry,
payout, and exit are not generally synchronized in time, the resulting
capital dynamics are generally transient and depend on the interaction
between financial returns and demographic timing, not on returns alone.
A tractable model that makes this interaction explicit, and that yields
closed-form expressions for the resulting capital trajectory, is
therefore of interest as a design tool for sponsors, as a benchmark for
the wider class of finite-horizon pooled investment mechanisms that
share this structure, and as a diagnostic tool for Ponzi-adjacent
schemes.

Existing mathematical treatments of such systems typically emphasize
one side of this interaction at the expense of the other. Models of
Ponzi schemes describe the timing of promised payments and redemptions
or, in economic models, the trust that keeps a scheme going
\citep{barlevy2025ponzi}; recruitment is often unbounded, as in \citet{parlar2026ponzi} and the
geometric-growth case of \citet{Par2602}. Where it is bounded, as in
epidemic-type models, the focus is on how a scheme spreads and takes off
\citep{fu2018ponzi}, or the coupling to a capital process with a lock-up
period is solved numerically \citep{BoylePeng2025}. Conversely, standard bounded-growth
population models capture saturation but not capital accumulation. The
framework developed here closes this gap with explicit solutions: it bounds the
pool of potential participants by a finite carrying capacity $N$, it
assigns every cohort the same fixed holding period $T$, and it
terminates at a finite operational horizon $t_\star$ defined by a
threshold on the active population
(Section~\ref{sec:active-pop-stopping}), rather than assuming that
recruitment must continue indefinitely. Participant growth is therefore
self-limiting rather than perpetual, and the model is built to capture
both the expansion and the eventual contraction of a finite-lifetime
investment system within a single closed-form framework.

This paper develops and analyses a \emph{quasi-logistic}
popu\-lation--capital model. Cumulative participation follows a logistic
growth law reflecting a finite pool of potential investors, while each
cohort remains active for a fixed lock-up period $T$ before redeeming
its principal. The active population is consequently obtained as the
difference between the cumulative logistic inflow process and a
time-shifted copy of that same process,
\begin{equation}
N(t)=N^{\mathrm{in}}(t)-N^{\mathrm{in}}(t-T)\,\mathds{1}_{\{t\geq T\}},
\label{eq:intro-active-population}
\end{equation}
where $\mathds{1}_{\{t \geq T\}}$ activates the delayed exit term once
the first cohort matures. This mechanical construction, here given
 in continuous time, converts the
familiar monotone logistic curve into a hump-shaped trajectory that
captures expansion, maturity, and contraction within one analytical
object, rather than requiring two independently fitted curves as typically done in
bi-logistic or substitution-type models. Formally, the active population
is a bi-logistic combination with opposite signs; we call it
quasi-logistic to distinguish it from bi-logistic growth with two
positive components, and the construction is the same as in
\citet{Par2602}. In discrete time, the
identical construction follows from replacing the continuous inflow
process with cohort sizes and the time shift $T$ by an integer delay.

Coupled to this population process, we introduce a capi\-tal-accumulation
model driven by four mechanisms: capital contributed by newly entering
participants, market returns earned on the pooled capital stock, fixed
non-com\-poun\-ding profit distributions paid to active participants, and
delayed principal repayments to departing cohorts. Despite the
finite-memory effects introduced by delayed redemption, the resulting
recursion remains fully tractable and admits explicit closed-form
solutions in both discrete and continuous time. The closed forms rest on
the logistic law; the solvency conditions do not. They hold for any
recruitment path (Section~\ref{sec:deficit}), so that a sponsor can limit
the cost without forecasting the uptake.

This paper is a focused, self-contained treatment of the quasi-logistic
case within the broader family of population--capital mechanisms
developed in \citet{Par2602}, which additionally considers
geometric-growth and modified SIR-based population processes; a separate
paper on the SIR-based case is in preparation. Isolating
the quasi-logistic mechanism here allows the interaction of logistic
saturation, fixed cohort lifetimes, delayed redemption, and capital
accumulation to be developed in full analytical detail, including
results that go beyond that work: present-value solvency conditions for any
recruitment path (Proposition~\ref{prop:deficit} and
Corollaries~\ref{cor:fullfunding}--\ref{cor:premium}; the basic criterion
is quoted there from the present paper), a sponsored savings
design, a discrete-to-continuous convergence proof and a
shorter-time-step generalization.

\vspace{0.4cm}
The contributions of the paper are fivefold.
\begin{enumerate}
\setlength{\itemsep}{2pt}
\item We derive a discrete-time population model in which logistic
cumulative inflows and deterministic cohort exits generate an explicit
quasi-logistic active population, and we give closed-form expressions
for the time at which this population peaks,
$t_{N,\mathrm{peak}}$~\eqref{QLtNpeak}, and for a threshold-based
stopping time $t_\star$ defining a finite operational horizon
(Section~\ref{sec:discrete-time}).
\item We couple this population process to a capital recursion
incorporating deposits, market returns, periodic profit distributions,
and delayed principal redemptions, and solve it explicitly in closed
form, $K_t$~\eqref{eq:K-disc}.
\item We develop the corresponding continuous-time limit
(Section~\ref{sec:continuous-time}), whose capital solution $K(t)$ is
expressed through Gauss hypergeometric functions~\eqref{eq:K-cont}, and
we prove (Theorem~\ref{thm:Stlimit}) that the discrete-time summation
defining the capital path converges to this continuous-time expression
as the time step shrinks.
\item We give solvency conditions that hold for any recruitment path,
logistic or not (Section~\ref{sec:deficit}): the outcome is decided by comparing the sponsor's own capital
with the present value of the spread $r-i$ on active deposits
(Proposition~\ref{prop:deficit}). This gives a full-funding rule for sponsors, in its
simplest form own capital of $gN$~\eqref{eq:gN}, a fixed amount $g$ for
each of $N$ participants that covers any uptake, a rule for admissions, and
explicit capital thresholds for the green, orange and red outcomes, in
which the sponsor's capital grows, shrinks without a missed payment, or
is exhausted
(Corollaries~\ref{cor:fullfunding} and~\ref{cor:thresholds}). Above the
required capital, prospering is only a matter of time, because the
bounded group limits the total cost, while the own capital keeps
earning. Below it, new deposits can hide the shortfall for years before the first payment is missed (Section~\ref{sec:thresholds}). The present-value
identity behind these results is standard; the contribution lies in what
follows from it for this contract. If the sponsor
fixes the premium rather than the rate, a fixed amount per participant
also covers every path of non-negative market returns
(Corollary~\ref{cor:premium}).
\item We suggest a sponsored fixed-rate savings design that matches the
model's contract and opens a route to philanthropy: a sponsor pays the
members of a bounded group a fixed premium over the market return, and
the closed forms give in advance the own capital that separates green,
orange and red outcomes. Existing sponsored savings and other pooled
arrangements correspond in part, and Section~\ref{sec:applications}
states for each how far the model applies;
detailed calibrations are left to future work.
\end{enumerate}

The remainder of the paper is organized as follows.
Section~\ref{sec:related-literature} situates the model within the
related literature. Section~\ref{sec:discrete-time} develops the
discrete-time formulation, derives the population and capital
solutions, and defines the traffic-light outcomes. Section~\ref{sec:continuous-time} develops the
continuous-time formulation, its hypergeometric capital solution, and
its relationship to the discrete-time model. Section~\ref{sec:deficit}
gives the conditions for solvency, which hold for any recruitment path. Section~\ref{sec:applications}
presents a sponsored fixed-rate savings design as a prospective application
of the model and demarcates the model from existing arrangements. Section~\ref{sec:conclusion} concludes. Three appendices follow:
\ref{app:table1} summarizes the model parameters and variables,
\ref{app:cont-formulas} derives the continuous-time solution for the
capital, and \ref{app:Stlimit} proves Theorem~\ref{thm:Stlimit}.

\subsection{Related literature}
\label{sec:related-literature}

This section relates the model to work on sponsored savings, on Ponzi
schemes, on capital flows, and on bounded population growth.

\paragraph{Sponsored savings and guaranteed returns}

Programmes that top up private savings have been studied empirically. In
a field experiment with about 14{,}000 tax filers, the offer of a match
raised both participation in and contributions to retirement accounts
\citep{duflo2006saving}. Matching generally raises participation, but
less than non-financial measures such as automatic enrolment
\citep{madrian2013matching}, and a matched-savings programme for house
purchase that ran from 1998 to 2003 had no lasting effect on ownership
\citep{grinstein2013ida}. This literature asks how savers respond, not
how much capital the sponsor must hold. The funding side is treated in
actuarial work: the theory of pension funding distinguishes when
promised benefits are paid for
\citep{trowbridge1952,bowers1976dynamics}, and guaranteed returns in life
insurance and pension funds are valued under uncertain investment
returns \citep{grosen2000fair,pennacchi1999value}. The gift contained in
an interest rate has long been measured for loans below the market rate,
as the present value of the interest given up \citep{schmidt1964charity}.
The present paper takes up the funding question for the simplest
contract, a fixed premium on a single deposit, and links it to the path
of recruitment; the market return is kept deterministic, so that the
conditions remain explicit.

\paragraph{Finite-horizon investment systems and Ponzi-type regimes}

The model does not represent a Ponzi or pyramid scheme in general, but a
broader class of finite-horizon investment systems, which remain solvent
or become insolvent depending on the parameters; Ponzi-type behaviour is
a possible outcome, not a defining assumption. The literature on Ponzi
schemes is nevertheless relevant, because it analyses systems in which
payments and redemptions depend on recruitment, new deposits, and
investment returns. The classic model of
\citet{artzrouni2009ponzi} describes a fund that promises more than it
earns by a first-order linear differential equation; discrete models
followed \citep{Parodi2013,atici2021discrete,parlar2026ponzi}, the
last two discussed in \citet[notes~15 and~19]{Par2602}. In these
two, a scheme can survive if deposits grow exponentially, sufficiently
faster than the promised return, which presupposes an unlimited number
of participants \citep{oconnell1988rational,BoylePeng2025}. \citet{perepelitsa2021crypto} adds a
maturity period and a general investment schedule, and asks when the
initial money runs out. In the equilibrium model of
\citet{barlevy2025ponzi}, participants decide whether to trust an
operator who may be a fraud without own capital, and every payment made
raises their trust; even so, the fraud cannot last, because new deposits
per period are bounded while the amount owed keeps rising. With a bounded
pool and a payout rate above the market return, solvency has to come from
own capital; how much is needed is the question of the present paper. The
review of \citet{BoylePeng2025} points out
that legitimate arrangements such as pay-as-you-go pensions can have
similar cash flows, but differ in their transparency and in the tools
available to steer them.

\paragraph{Capital-flow models}

The capital process builds on the deterministic $abc$-model of a Ponzi
system \citep{Parodi2013}, which describes a pool by recursive equations
with growing inflows and outflows; its solution combines three
exponential components, hence the name. \citet{Par14} extended it to
volatile markets by an inhomogeneous geometric Brownian motion, with
exponentially growing entries, a fixed investment period, and a
stochastic market return $i$. The equation without volatility gives the
expected capital path and ends fatally, whereas simulated outcomes
survive much longer. The present paper replaces the exponential entries
by logistic ones. The finite carrying capacity changes the long-run
behaviour of the active population, and integrals of logistic functions
take the place of the exponential terms, which leads to the
hypergeometric expressions of Section~\ref{sec:continuous-time}. If multiplicative volatility were added, the
expected capital path would still coincide with the deterministic
solution, and the variance would follow from a linear equation; the
probability of a red outcome, however, would in general have to be
computed numerically.

\paragraph{Bounded growth, finite lifetimes and delay}

Cumulative entries follow the logistic law, the canonical model of growth
subject to a carrying capacity \citep{verhulst1838,bacaer2011verhulst};
here, the carrying capacity is the finite stock of potential
participants. The active population is obtained by subtracting the
delayed exits, which makes it rise and fall. Two logistic components are
also combined in bi-logistic growth \citep{meyer1994bilogistic}, with
positive contributions only, and in models of technological substitution
\citep{fisher1971technological,marchetti1979transition}, where a
technology declines because a successor displaces it. Here, the second
component is not fitted but generated mechanically, as a delayed copy of
the first, and the active population peaks when the current entries equal
the delayed ones.

The fixed lock-up period is a deterministic residence time, as in renewal
and age-structured population models \citep{boldin2024renewal}, or a
pipe\-line delay in the terms of system dynamics
\citep{forrester1961industrial}. The model is not a general delay
differential equation, in which the delayed term may depend on the
unknown trajectory, as in the SIR-type model of \citet{BoylePeng2025},
where only current investors recruit. Here, recruitment depends on
everyone who has entered so far, including former participants, so that
the logistic closed form carries over to the active population, the
stopping time, and the capital. The hump-shaped trajectory resembles the
infected compartment of the SIR model \citep{kermack1927}, in which,
however, removal is proportional to the current number of infected. In
the exact discrete-time solution of \citet{Lem26}, this number is an
approximately exponential component multiplied by a decreasing factor; a
related decomposition occurs here
(Section~\ref{sec:traffic-light}).

\paragraph{Positioning}

The literature thus supplies the ingredients of the present framework --
logistic growth, cohorts with finite residence times, actuarial funding
conditions, and recruitment with delayed redemption -- but not their
combination in closed form. \citet{BoylePeng2025} couple an SIR
population to a wealth process with a lock-up period and proceed
numerically, as do simulations of the diffusion of Ponzi schemes in
social networks \citep{fu2018ponzi} and agent-based models
\citep{pellizzari2026madoff}. In \citet{parlar2026ponzi} and in the SIR-type model of
\citet{BoylePeng2025}, the pool starts with the first deposits alone and
earns no market return; in \citet{fu2018ponzi}, own capital only covers
the costs of the start. These three works do not ask how much own capital
is needed to meet all payments. Analytically tractable scenarios with
bounded recruitment were developed only recently in \citet{Par2602}; the
present paper adds the solvency conditions for any recruitment path, the
convergence of the discrete to the continuous solution, and the sponsored
savings design.

\section{Discrete-time formulation}
\label{sec:discrete-time}

In Sections~\ref{sec:pop-model} and~\ref{sec:cap-model}, population and capital are modelled on a natural number time grid, $t \in \mathbb{N}_0$ (using time steps $\Delta t = 1$), whereas Section~\ref{sec:dt} uses a real number time grid with constant time steps $0<\Delta t \le 1$. A time step is one period, which may be a month, a quarter or a year, and the rates $n$, $r$ and $i$ are rates per period; Section~\ref{sec:dt} relates them to annual rates. Constant rates are needed for the closed forms, not for the solvency conditions of Section~\ref{sec:deficit}.

\subsection{Population model}
\label{sec:pop-model}

\subsubsection{Cumulative population}

We denote by $N_t^{\mathrm{in}}$ the \emph{cumulative population}, i.e., the
total number of individuals that have ever entered the system up to time
$t$. We model $N_t^{\mathrm{in}}$ by the recursion
\begin{equation}
N_t^{\mathrm{in}} = (1+n_t)\,N_{t-1}^{\mathrm{in}},\qquad N_0^{\mathrm{in}} = N_0>0,
\label{eq:cum-dyn}
\end{equation}
where the effective growth rate $n_t$ is time-varying and given by
\begin{equation}
n_t = \frac{n}{1 + a(1+n)^t},
\qquad
a = \frac{N_0}{N-N_0},
\label{eq:n_t-def}
\end{equation}
for fixed parameters $n>0$ and $N>N_0$. The parameter $N$ can be
interpreted as a \emph{carrying capacity} and $n$ as an initial,
approximately constant growth rate. The factor $a$ -- the ratio of the first cohort to the rest of the
pool, small when $N_0\ll N$, so that $n_t\approx n$ at the start -- is
chosen such that the recursion is consistent with the carrying-capacity
interpretation.

The sequence $(n_t)_{t\ge 0}$ is strictly decreasing in $t$ and
captures saturation: when $N_t^{\mathrm{in}}$ is small, growth is close to the
baseline rate $n$, whereas as $N_t^{\mathrm{in}}$ approaches $N$, the growth
rate shrinks.

\subsubsection{Logistic solution for infinite horizon}

\begin{proposition}[Cumulative population]
The recursion \eqref{eq:cum-dyn} with $n_t$ given by
\eqref{eq:n_t-def} admits the explicit solution
\begin{equation}
N_t^{\mathrm{in}} =\frac{N}{1 + c(1+n)^{-t}},
\qquad c = \frac{N-N_0}{N_0}=\frac{1}{a}.
\label{eq:logistic-sol}
\end{equation}
\end{proposition}

\begin{proof}
Define $x_t := c(1+n)^{-t}$, so that $x_{t-1} = (1+n)x_t$ is a linear recursion forming a geometric progression. Then
\[
N_t^{\mathrm{in}} = \frac{N}{1+x_t},
\quad
N_{t-1}^{\mathrm{in}} = \frac{N}{1+x_{t-1}}.
\]
Hence
\[
\frac{N_t^{\mathrm{in}}}{N_{t-1}^{\mathrm{in}}}
=
\frac{1+x_{t-1}}{1+x_t}
=
\frac{1+(1+n)x_t}{1+x_t}
=
1 + \frac{n x_t}{1+x_t}.
\]
Using the definition of $a$ and $c$ one checks that
\[
n_t
=
\frac{n x_t}{1+x_t}.
\]
Thus $N_t^{\mathrm{in}} = (1+n_t)N_{t-1}^{\mathrm{in}}$ holds. The initial condition
$N_0^{\mathrm{in}}=N_0$ is also satisfied by the choice of $c$. 
For an alternative proof by means of explicit iteration and telescoping, see
\citet[note~5]{Par2602}.
\end{proof}

\paragraph{Interpretation}
Equation \eqref{eq:logistic-sol} provides the familiar \textit{discrete-time
logistic curve}. The cumulative population grows approximately
geometrically at rate $n$ for small $t$ and converges to the carrying
capacity $N$ for large $t$. The convergence is faster for larger
growth rates $n$ and depends on the initial population fraction
$N_0/N$ (equivalently, the ratio $N/N_0$).

An altered population evolution is caused by introducing some finite lifetime for the agents. In the following subsections, three characteristic times are introduced that lead to or describe what is called quasi-logistic behaviour, namely, finite lifetime, population peak time, and stopping time for a target population.

\subsubsection{Finite lifetime and active population}

The number of new entrants (i.e., the size of a new cohort or the \emph{birth flow} in general) at time $t \ge 1$ is defined as
\begin{equation}
B_t := N_t^{\mathrm{in}} - N_{t-1}^{\mathrm{in}} = n_t\,N_{t-1}^{\mathrm{in}},
\label{eq:B_t-def}
\end{equation}
with initial value $B_0 = N_0$, and where the second equation is an immediate consequence of the defining recursion \eqref{eq:cum-dyn}. Thus, $B_t$ represents the size of the cohort of investors entering the system at time $t$.

As an extension of the logistic model, we assume that each cohort has a fixed participation time (lifetime, waiting time) of $T \in \mathbb{N}$ periods, corresponding to a strictly applied waiting or lock-up period. A cohort entering at time $s$ remains active for $T$ periods and exits deterministically at time $s + T$. Thus there are $T$ overlapping cohorts of different ages constituting the active population. Hence, the \emph{active population} at time $t$ consists of all cohorts that entered during the previous $T$ periods. More precisely:
\begin{itemize}
\setlength{\itemsep}{-5pt}
\item If $t < T$, all cohorts that have entered remain active. By telescoping,
\begin{equation}
N_t = \sum_{s=0}^{t} B_s = N_t^{\mathrm{in}}.
\label{eq:N_active_preT}
\end{equation}
\item If $t \ge T$, only the most recent $T$ cohorts remain active, hence
\begin{equation}
N_t = \sum_{s=t-T+1}^{t} B_s = N_t^{\mathrm{in}} - N_{t-T}^{\mathrm{in}}.
\label{eq:N_active_diff}
\end{equation}
\end{itemize}

Thus, the active population can be interpreted as the difference between logistic cumulative inflows and delayed outflows. Combining both regimes by means of the common indicator function $\mathds{1}_{\{t \ge T\}}$, we obtain the unified representation, expressed as
\begin{proposition}[Active population with finite lifetime]
Let $(B_t)_{t \ge 0}$ be a sequence of non-negative cohort inflows and fix a lifetime $T \in \mathbb{N}$. Define the cumulative inflow
\[
N_t^{\mathrm{in}} := \sum_{s=0}^{t} B_s.
\]
Then the active population at time $t$ is given by
\begin{equation}
N_t = \sum_{s=\max(0,\,t-T+1)}^{t} B_s
= N_t^{\mathrm{in}} - N_{t-T}^{\mathrm{in}}\,\mathds{1}_{\{t \ge T\}},
\label{eq:prop-active-pop}
\end{equation}
and satisfies the recursion
\begin{equation}
N_t = N_{t-1} + B_t - B_{t-T}\,\mathds{1}_{\{t \ge T\}}.
\label{eq:prop-active-pop-rec}
\end{equation}
\end{proposition}

\begin{proof}
Combining the cases \eqref{eq:N_active_preT} and \eqref{eq:N_active_diff}, where the latter term represents the cohort exiting at time $t$ and is activated via the indicator function, readily yields \eqref{eq:prop-active-pop}.
For the recursion, note that $N_{t-1} = \sum_{s=\max(0,\,t-T)}^{t-1} B_s$. Adding $B_t$ and removing $B_{t-T}$ when $t \ge T$ gives \eqref{eq:prop-active-pop-rec}.
\end{proof}

\subsubsection{Population peak time}

Whereas the cumulative inflow \(N_t^{\mathrm{in}}/N\), the limit of an unlimited investment horizon (\(T\to\infty\)), increases sigmoidally toward 1, the normalized number of active participants, \(N_t/N\), has a pronounced hump-shaped profile for a finite investment duration (Figure~\ref{Fig1}(a)). The active-investor population reaches its maximum value, \(N_{t_{N,\mathrm{peak}}} \equiv N(t_{N,\mathrm{peak}})\), at the peak time \(t_{N,\mathrm{peak}}\). Both quantities are obtained from the condition \[ \Delta N_t = N_t - N_{t-1} = 0 , \] or, equivalently, by using the recursion relation~\eqref{eq:prop-active-pop-rec}, \[ B_t = B_{t-T} \qquad (t>T). \] This yields \begin{equation} t_{N,\mathrm{peak}} = \frac{T+1}{2} + \frac{\ln \!\left( \frac{N}{N_0}-1 \right)} {\ln(1+n)}. \label{QLtNpeak} \end{equation} The height of the peak follows by inserting \eqref{eq:logistic-sol} into \eqref{eq:prop-active-pop}: for \(t\ge T\), \[ N_t \,\le\, N\,\frac{(1+n)^{T/2}-1}{(1+n)^{T/2}+1}, \] and the peak reaches this bound up to the rounding to integer dates. As a share of \(N\), it depends only on \(n\) and \(T\), not on \(N_0\). If no more than this number have entered before the first cohort leaves, as in all examples here, it is also the largest number of deposits held at once, the \(\bar N\) of Section~\ref{sec:standing}. For example, for the parameter values used in Figure~\ref{Fig1} with $T=6$, \(N/N_0=100\) and \(n=10\%\), this gives an extremum at \( \left( t_{N,\mathrm{peak}}, \frac{N_{t_{N,\mathrm{peak}}}}{N} \right) = (51.7,\,0.142) \) on the dashed curve for \(\Delta t=1\); the discrete maximum lies at the integer date \(\lfloor t_{N,\mathrm{peak}}\rfloor\).

 \subsubsection{Stopping time for a population threshold}
\label{sec:active-pop-stopping}

In the limiting case where all investors have exited, the active population satisfies \(N_t=0\). In the present real-valued model, however, the active population approaches zero only asymptotically and therefore does not vanish at any finite time. For practical purposes, it is therefore necessary to introduce a stopping criterion and terminate the system once the active population falls below a prescribed threshold. To this end, we define a small threshold \(N_\star>0\) and the associated stopping time \(t_\star\) with \(N_{t_\star}=N_\star\), interpreted as the termination time of the investment scheme.  The stopping time is obtained by solving equation~\eqref{eq:N_active_diff} for \(t\) after substituting the logistic solution~\eqref{eq:logistic-sol}. This leads to a quadratic equation in the logistic scaling variable and yields \begin{equation} t_\star \equiv t(N_\star) = \frac{\ln u^{+}}{\ln(1+n)}, \label{eq:t-star-discrete} \end{equation} where
\begin{equation} u^{\pm} = \frac{-B \pm \sqrt{B^2-4AC}}{2A}; \end{equation} the root \(u^-\) belongs to the rising phase and applies only if \(\ln u^-/\ln(1+n)\ge T\), since~\eqref{eq:N_active_diff} holds for \(t\ge T\); in the examples of this paper it does not. In discrete time, \(t_\star\) is taken as the first date at which \(N_t<N_\star\).
The coefficients are
\begin{equation} \begin{aligned}
A &= \left(\frac{N_0}{N-N_0}\right)^2, \qquad C = (1+n)^T,\\
B &= \frac{N_0}{N-N_0}\frac{N}{N_\star} \left[ 1+\frac{N_\star}{N} -\left(1-\frac{N_\star}{N}\right)(1+n)^T \right].
\end{aligned} \end{equation}
The coefficients are those of \citet[eq.~86]{Par2602}, each multiplied by the common factor \[ \frac{(1+n)^T(N_0/N_\star)} {\left(1-N_0/N\right)^2}, \] which leaves \(u^{\pm}\) unchanged. The stopping time \(t_\star\) defines the finite operational horizon of the scheme; for \(N_\star\approx1\) it corresponds in practice to the departure of the last remaining investor. Whether all obligations have been fulfilled by then, and how much capital remains, depends on the capital process, to which we now turn.

\subsection{Capital investment model}
\label{sec:cap-model}

\subsubsection{Economic mechanism}
\label{sec:econ-mech}

We now introduce a capital process $K_t$, which is driven by the
population dynamics. The operator of the pool, who contributes own
capital, is called the promoter; a promoter who uses this capital to pay
more than the market return acts as a sponsor. The specifications are:

\begin{itemize}
\setlength{\itemsep}{0pt}
\item $K_t$ is the total capital stock in the system at time $t\ge 0$.
\item The number of active investors $N_t$ is determined by the quasi-logistic
population model introduced in the previous section.
\item Each investor of a cohort contributes a fixed amount
$I_0$ (the principal) and receives a fixed profit payment at rate $r$ per period. Thus,
profit payments are proportional to the total invested
principal, i.e. $r I_0 N_{t-1}$, and are independent of the current
capital stock $K_{t-1}$.
\item Each cohort withdraws its principal after $T$ periods.
\item Capital also grows at a market rate of return $i$ per period, taken to be safe, such as the yield of government bonds.
\end{itemize}

Key peculiarities of the system are its limi\-ted duration (finite horizon) and, linked to it, the possibility of solvency, and even of a green outcome, when the payout rate exceeds the market return, $r>i$, provided that the own capital suffices (Section~\ref{sec:deficit}).

\paragraph{Note on the contractual liability}
The profit payment specified in this model is a simple, non-compounding
payment calculated on the participant's initial principal. Thus, an
investor who contributes $I_0$ and remains active for $T$ periods
receives $T$ coupons each of value $rI_0$ and hence a total contractual profit
\[
P=rI_0T,
\]
in addition to the repayment of the principal $I_0$ at exit. Unpaid
profit is not added to the investor's balance and does not itself
generate further promised returns. Consequently, the model does not
describe a compound-interest liability structure. This assumption is
deliberate: it defines a fixed-payout pooled investment product and
permits the effect of cohort timing and delayed redemption to be studied
separately from the accumulation of contractual claims.

The model counts participations rather than persons: each unit of
$N_t$ is one principal $I_0$ held for $T$ periods, and $N$ is the
number of participations the pool can supply. An individual investor
can therefore raise their profit beyond $P$ in two ways: by
representing several participations, up to a whole cohort, and entering
with the corresponding sum of principals; or, if $t_\star\ge mT$ for
some $m\in\mathbb{N}$, $m\ge1$, by taking part up to $m$ times in
succession, each time after the previous principal has been repaid.

The non-compounding payment also limits the interpretation of the
model, which does not represent products promising compound returns. If promised returns were instead credited to an accumulating investor
balance -- that is, added to the investor's account and themselves
earning the promised rate, as in a savings account with compound
interest -- the liability process would be different and declining participation would not
necessarily have the same effect on solvency. The present paper treats such a compound-liability formulation, in
which the pool's obligations grow at the promised rate until
redemption, as a possible extension.

\begin{figure*}[t]
\centering
\includegraphics[width=0.48\textwidth]{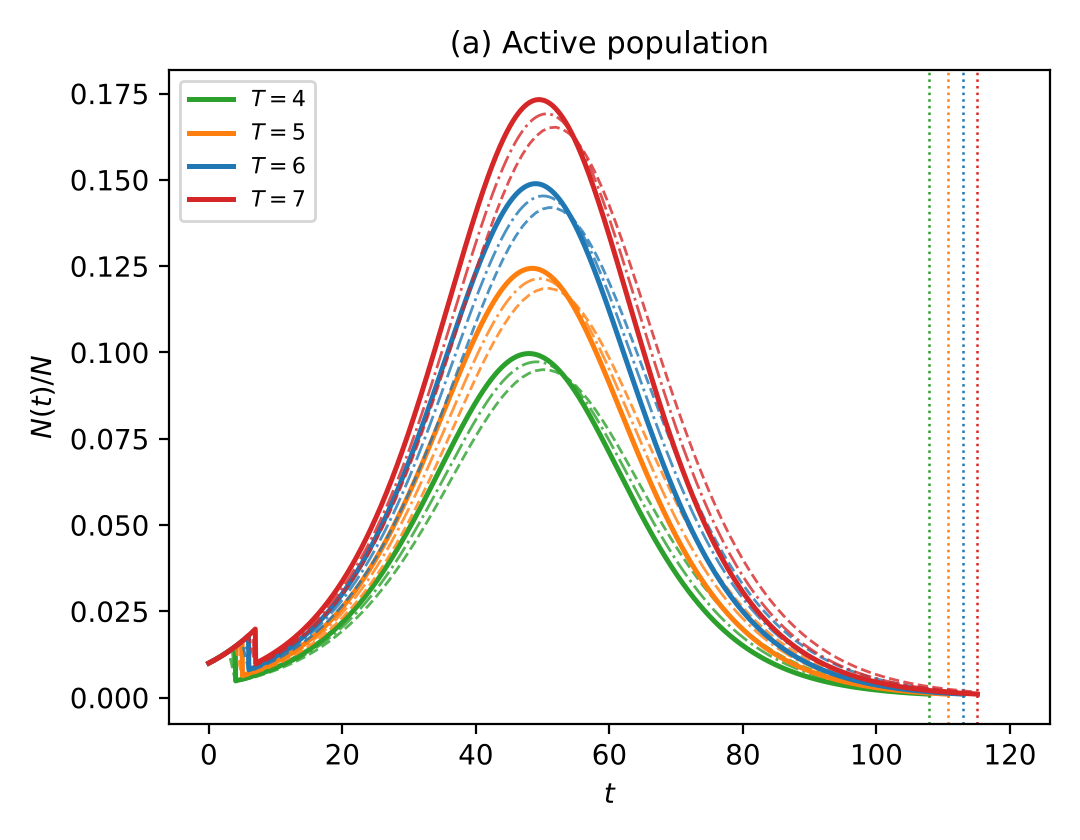}
\hfill
\includegraphics[width=0.48\textwidth]{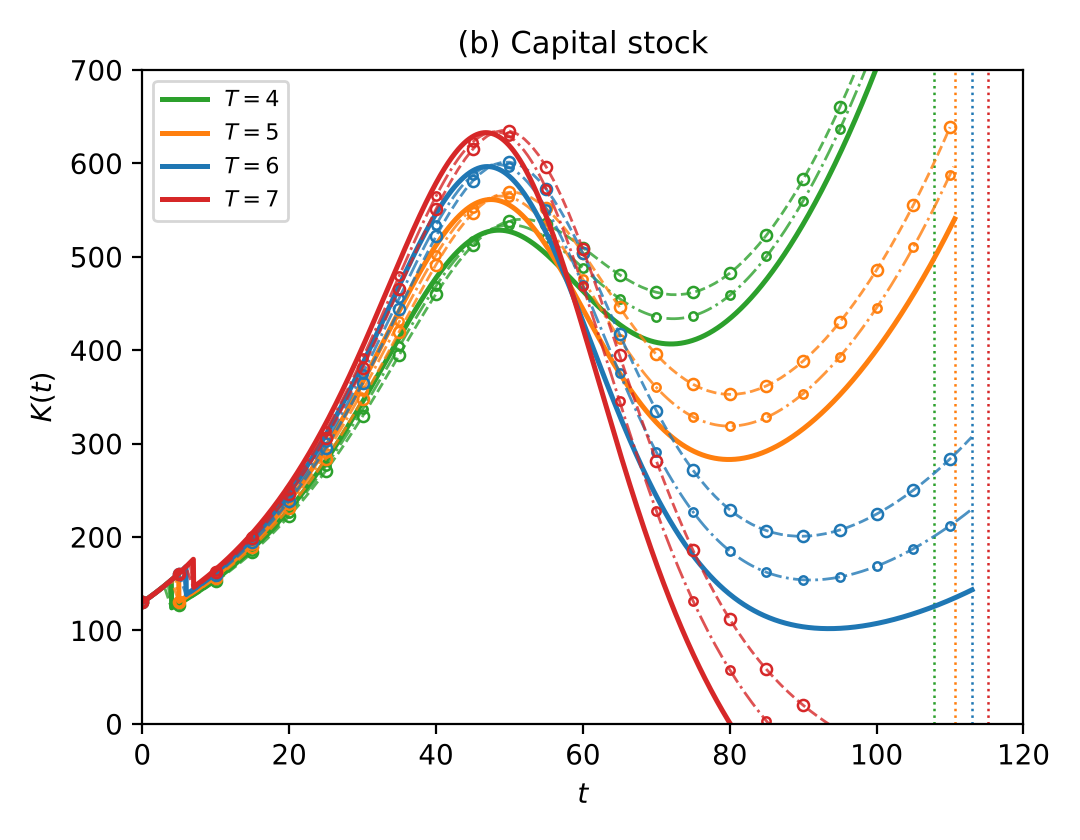}
\caption{(a) Active population for lock-up times $T=4,\,5,\,6,\,7$: discrete cases with time steps $\Delta t = 1$ (dashed lines) and $0.5$ (dot-dashed lines) and the continuous case (solid lines). Vertical lines indicate the continuous-time stopping times $t_\star$~\eqref{eq:t-star} for $N_\star=1$.
(b) Capital flows based on the active populations shown in panel~(a): discrete closed form for $\Delta t=1$ (dashed lines) and $0.5$ (dot-dashed lines), with the corresponding recursive solutions overlaid as open circles every 5 time units, and the continuous case (solid lines). Vertical lines indicate the same stopping times $t_\star$ as in panel~(a). Other parameter values (illustrative, with rates per period): $N=1000$, $N_0=10$, $K_0^\mathrm{pro}=100$, $I_0=3$, $n=10\%$, $r=5\%$, $i=3\%$.}
\label{Fig1}
\end{figure*}

\subsubsection{Recursive capital dynamics}

The dynamics of $K_t$ can be expressed as a delay recursion equation with memory $T$. Starting with an initial capital $K_0$, we have for $t\ge 1$
\begin{equation}\begin{aligned}
K_t &=(1+i)K_{t-1}+ I_0 B_t - r I_0 N_{t-1} - I_0 B_{t-T}\,\mathds{1}_{\{t \ge T\}}\\
&=(1+i)K_{t-1}+ I_0 N_{t-1}^{\mathrm{in}}\,(n_t - r) \\
&  \quad- I_0 N_{t-T-1}^{\mathrm{in}}(n_{t-T}-r)\,\mathds{1}_{\{t \ge T\}}.
\label{eq:K-rec}
\end{aligned}\end{equation}
Here:
\begin{itemize}
\item The initial capital is the sum of the promoter's initial endowment $K_0^{\text{pro}}$ and the first cohort's principals $I_0N_0$, i.e., $K_0 \equiv K_0^{\text{pro}} + I_0N_0$.
\item $i\,K_{t-1}$: capital growth on the stock inherited from
period $t-1$ due to market exposure.
\item $I_0 N_{t-1}^{\mathrm{in}}(n_t - r)$: net contribution from the
population growth and return on investments, i.e., combining inflows at rate $n_t$ and profit
payments at rate $r$, which both are scaled by the cumulative population
$N_{t-1}^{\mathrm{in}}$.
\item $I_0 B_{t-T}$: For $t\ge T$, withdrawals become active and the recursion is
augmented by a term that removes the principal of cohorts that have
completed their lifetime $T$.
\end{itemize}
The second line rewrites $B_t$ and (for $t>T$) $B_{t-T}$ via
$B_t=n_tN_{t-1}^{\mathrm{in}}$~\eqref{eq:B_t-def} together with the active-population
identity $N_{t-1}=N_{t-1}^{\mathrm{in}}-N_{t-1-T}^{\mathrm{in}}\mathds{1}_{\{t-1\ge T\}}$; it is
an exact rewriting of the first line for every $t>T$. At $t=T$ itself the
withdrawal is the base cohort $B_0=N_0$, which is a boundary value rather
than an instance of the general formula $B_{t-T}=n_{t-T}N_{t-T-1}^{\mathrm{in}}$
(there is no $N_{-1}^{\mathrm{in}}$); this boundary case is treated directly, via
$B_0=N_0$, in the proof of Proposition~3 below.

As shown below, the resulting dynamics can be solved explicitly, yielding a quasi-logistic closed-form solution.

\subsubsection{Quasi-logistic solution}

We now provide a unified explicit solution for $K_t$ in normalized
quasi-logistic form. Instead of treating the regimes $t<T$ and $t\ge T$
separately, we combine them using an indicator function.

\begin{proposition}[Quasi-logistic capital flow in discrete time]
For all $t\ge 0$ ($t \in \mathbb{N}$), the solution for $K_t$ can be written as
\begin{eqnarray}
K_t&=& K_0^{\text{pro}}(1+i)^t+I_0N_0 \Big( T_t - T_{t-T}\,\mathds{1}_{\{t\ge T\}} \Big)\label{eq:K-disc}\\
 & & T_t \equiv   \Big( 1+ S_t \Big) (1+i)^t\\
 & & S_t  \equiv  \sigma \sum_{k=1}^{t}\left(\frac{1+n}{1+i}\right)^{k}n_{k-1}(n_k - r),\label{eq:S-disc}
\end{eqnarray}
with $S_0=0$ and a constant
\begin{equation}
\sigma =\left[ \bigl(1 - \frac{N_0}{N}\bigr)n(1+n) \right]^{-1},
\label{eq:sigma-def}
\end{equation}
and where $\mathds{1}_{\{t\ge T\}}$ denotes the indicator function.
\end{proposition}

We call this solution closed because it gives $K_t$ directly, without the
capital at earlier dates; the sum~\eqref{eq:S-disc} over the known cohort
growth rates remains.

\begin{proof}[Proof sketch]
Start with $0\le t <T$. Divide \eqref{eq:K-rec} by $(1+i)^t$ and define
$k_t := K_t/(1+i)^t$. Then
\[
k_t = k_{t-1} + I_0 N_{t-1}^{\mathrm{in}}\,\frac{n_t - r}{(1+i)^t}.
\]
This transformation removes the homogeneous growth component and reduces
the recursion to a summation of discounted net inflows. Iterating from $t=1$ to $t$ gives
\[
k_t = K_0+I_0 \sum_{k=1}^{t} \frac{N_{k-1}^{\mathrm{in}}}{(1+i)^k} (n_k - r).
\]
Using the explicit logistic form \eqref{eq:logistic-sol} for
$N_{k-1}^{\mathrm{in}}$ together with the definition of $n_k$ in
\eqref{eq:n_t-def} and some algebra, one can factor out
$N_0 \sigma$ and obtain exactly \eqref{eq:S-disc}. Multiplying
by $(1+i)^t$ then yields \eqref{eq:K-disc} without the post-$T$-correction term.

At $t = T$ the capital becomes $K_T=(1+i)^T\big[K_0+I_0 N_0 S_T\big]-I_0N_0$, where the subtracted term accounts for the first-time withdrawals. Proceeding analogously to above, but starting the iteration at $t=T$, the exit correction naturally produces the shifted term $(1+i)^{-T}(1+S_{t-T})$ multiplied by the indicator
$\mathds{1}_{\{t\ge T\}}$. Inserting $K_T$ and multiplying by $(1+i)^t$ completes the proof.
\end{proof}

\paragraph{Interpretation}
The factor $(1+i)^t$ captures baseline geometric capital growth, while
$S_t$ summarizes the cumulative contribution of all cohorts up to
time $t$. The weights $\left(\frac{1+n}{1+i}\right)^k$ encode the
interaction between population growth and capital accumulation, and the
term $n_{k-1}(n_k - r)$ reflects the net contribution arising from
demographic expansion and profit dynamics.

The indicator term introduces the finite-lifetime correction. For
$t<T$, it vanishes and the expression reduces to pure accumulation.
For $t\ge T$, the subtraction
\[
(1+i)^{-T}\bigl(1+S_{t-T}\bigr)
\]
removes the contributions of cohorts that have exited after $T$
periods: since each cohort leaves exactly $T$ periods after it entered,
the exits repeat the entries with a delay of $T$, and their accumulated
value at time $t$ is that of the entries at time $t-T$,
$I_0N_0(1+S_{t-T})(1+i)^{t-T}$.


\subsubsection{Characteristic features}

\paragraph{Traffic-light scenarios}
\label{sec:traffic-light}
We call the operation of the scheme from the first cohort to the stopping time $t_\star$ of Section~\ref{sec:active-pop-stopping} a \emph{run}. It reaches a natural termination when the active investor population becomes negligible, for example when $N_\star=0.99$, corresponding to fewer than one remaining investor on average. At this point essentially all participants have completed their investment cycle of duration $T$ and, in a solvent run, have received the promised total profit $P=rI_0T$. The run ends there: entries stop, and the fewer than $N_\star$ participants still active are repaid from $K_{t_\star}$, which changes the outcome by less than one deposit. The outcome of the scheme is then determined by the promoter's residual capital stock $K_{t_\star}$. If $K_{t_\star}>K_0^{\mathrm{pro}}$, the promoter realizes a positive net gain in addition to the profits received by all investors. This favourable outcome is referred to as a \emph{green traffic-light scenario} (we adopt the characterization used in \citet{Par2602}, where orange is called yellow). Conversely, if $0\le K_{t_\star}\le K_0^{\mathrm{pro}}$, the scheme remains solvent throughout its lifetime and all investors receive their contractual profits, but the promoter ends with no more capital than originally committed. This case is denoted an \emph{orange traffic-light scenario}. In the payout-heavy regime $r>i$ studied here, even a green promoter
ends below what its capital would have earned in the market,
$K_{t_\star}<K_0^{\mathrm{pro}}(1+i)^{t_\star}$, as in all four cases
of Figure~\ref{Fig1}, so that part of the potential market return goes
to the participating investors. Consequently, operating the scheme may be interpreted as an activity motivated not solely by profit maximization but also by objectives such as profit sharing, philanthropic engagement, economic promotion, or the provision of investment opportunities to a broader group of participants.  A third possibility arises when the capital stock becomes depleted before the stopping time, that is, when $K_t<0$ for some $t\le t_\star$. In this case the scheme collapses before all obligations can be fulfilled, producing losses for both the promoter and at least part of the investor population. This outcome is classified as a \emph{red traffic-light scenario} and exhibits the characteristic failure mode commonly associated with unsustainable Ponzi- or snowball-type systems. Section~\ref{sec:deficit} turns these definitions into conditions on the own capital: the solvency rule~\eqref{eq:solvency} separates red from orange, the green threshold of Corollary~\ref{cor:thresholds} separates orange from green, and the full-funding rule~\eqref{eq:full-funding} keeps every deposit covered throughout. A payout rate $r>i$ does not by itself make a run insolvent, but it makes own capital indispensable.

\paragraph{Asymmetric capital allocation}
In the payout-heavy regime $r>i$, illustrated in Figure~\ref{Fig1}
($r=5\%>i=3\%$), the participants receive the agreed profits while the
promoter realizes a return below the market return. Invested directly,
the own capital would grow to $K_0^{\mathrm{pro}}(1+i)^{t_\star}$; in the
scheme it ends at $K_{t_\star}$, and the promoter's effective rate of
return,
\begin{equation}
i_\star = \left( \frac{K_{t_\star}}{K_0^{\mathrm{pro}}} \right)^{1/t_\star} -1,
\end{equation}
falls below the market rate: by the final capital~\eqref{eq:final-capital}
of Corollary~\ref{cor:thresholds}, $i_\star<i$ if and only if
$K^{\mathrm{req}}_{t_\star}>0$, which holds for $r>i$ in any scheme with
more than a negligible number of participants. In Figure~\ref{Fig1},
$i_\star\approx2.1\%$, $1.8\%$ and $1.1\%$ for $T=4$, 5 and 6, while for
$T=7$ the capital turns negative before $t_\star$, a red outcome. For
$r\le i$ the promoter earns the market return on the temporary
``float'' of deposits, and $i_\star\ge i$ (Section~\ref{sec:deficit}).
Within the regime $r>i$, the difference between the promoter's
counterfactual market return and the realized return,
$(1+i)^{t_\star}K^{\mathrm{req}}_{t_\star}$, can be interpreted as a
transfer of economic surplus from the promoter to participating
investors, and the framework may be viewed as an abstract model of
voluntary surplus transfer. Beyond investment schemes, it may offer
insight into systems in which a capital provider intentionally forgoes
part of the attainable return in order to benefit other participants,
including philanthropic endowments and foundations, subsidization
programmes, matched-savings schemes, and related public-interest
initiatives; Section~\ref{sec:app-design} turns this reading into a
sponsored savings design.

\paragraph{Relation to a modified SIR-type model}
The hump-shaped trajectory invites comparison with a modified discrete-time SIR (susceptible--infected--removed) system, in which the effective growth rate of the infected population decreases as the pool of susceptible individuals becomes depleted. In \citet{Lem26}, the infected population admits the representation
\begin{equation}
I_t = I_0 \left( \frac{1+\beta}{1+\gamma} \right)^t p_t,
\end{equation}
where \(\beta\) and \(\gamma\) denote the infection and recovery rates, respectively, and \(p_t\) is a decreasing multiplicative correction factor accounting for the finite stock of susceptible individuals. A similar structure arises in the present population model: for \(t<T\), the active population is \(N_t^{\mathrm{in}}\), and the explicit solution \eqref{eq:logistic-sol} can be rewritten as
\begin{equation}
N_t^{\mathrm{in}} = N_0(1+n)^t \frac{1+a}{1+a(1+n)^t}.
\label{Nt2}
\end{equation}
In both settings, the dynamics may be interpreted as exponential growth moderated by a time-dependent damping factor. Within the modified SIR framework, logistic growth can be recovered during the first lock-up interval by imposing a delayed onset of recovery, i.e. by setting \(\gamma=0\) for \(t<T_0\le T\). The formal correspondence ceases once recovery becomes active. The reason is that the departure mechanisms differ fundamentally: in the present model, \(\Delta N_t^{\mathrm{out}} = B_{t-T}\), i.e.\ delayed, whereas in the SIR framework \(\Delta I_t^{\mathrm{out}} \propto I_t\). Nevertheless, both models generate hump-shaped trajectories. The hump gives both models a finite horizon: as the active population falls back towards zero, the stopping time $t_\star$ is well defined, almost no principal is still owed at $t_\star$, and $K_{t_\star}$ settles the traffic-light outcome. Solvency itself does not require the hump (Section~\ref{sec:deficit}). An SIR-inspired investment framework was developed in \citet{Par2602} and compared with the quasi-logistic formulation; the resulting capital dynamics are qualitatively similar.

\subsection{Shorter-period rates and constant time scales}
\label{sec:dt}

The preceding analysis uses a unit time step, with all rates per period. If the rates are known per year and a year has $m$ periods, the exact conversion is $(1+i)^{1/m}-1$ for the market return, and likewise for $n$; a yearly payout rate $r$ paid in $m$ instalments is $r/m$ per period. The choice of the period then matters little: with monthly instead of yearly periods, the design of Section~\ref{sec:app-design} runs for 27.7 instead of 28 years and requires CHF~198{,}300 instead of CHF~193{,}700, because entries and payouts occur earlier within the year.

To approach the conti\-nuous-time limit, we now represent time on a grid with arbitrary spacing \(\Delta t>0\). Following the standard passage towards continuous time, this extension requires only a straightforward rescaling of the discrete variables:
\begin{itemize} \setlength{\itemsep}{0pt}
\item The time step is set to \(\Delta t\), for example, with the year as the unit, \(\Delta t=0.25\) for quarterly steps. \item Using an index \(s\in\mathbb{N}\), physical time \(t\) is represented by \begin{equation} t=s\,\Delta t. \end{equation} \item Accordingly, the lock-up period \(T\) is represented by the integer index \begin{equation} T_s=\lfloor T/\Delta t \rfloor, \end{equation} i.e., \(T/\Delta t\) rounded to the next lower integer (an integer in all examples here). \item The rates per unit of time are replaced by \begin{equation} n\mapsto n\Delta t, \qquad i\mapsto i\Delta t, \qquad r\mapsto r\Delta t . \end{equation} \item Time-dependent quantities such as \(n_t\), \(N_t\), \(K_t\), and \(S_t\) are written as \(n_s^{(\Delta t)}\), \(N_s^{(\Delta t)}\), \(K_s^{(\Delta t)}\), and \(S_s^{(\Delta t)}\), respectively. The superscript \((\Delta t)\) merely emphasizes the dependence on the chosen time step.
\end{itemize}
Unlike the exact conversion above, this Euler scaling does not preserve annual growth factors, but it has the same continuous-time limit (Section~\ref{sec:comparison-discrete-continuous}).

For this \(\Delta t\)-generalization, recursion \eqref{eq:K-rec} is correspondingly modified to
\begin{equation}\begin{aligned}
K_s^{(\Delta t)} &=(1+i\Delta t)K_{s-1}^{(\Delta t)}+ I_0 N_{s-1}^{\mathrm{in}}\,(n^{(\Delta t)}_s - r\Delta t) \\
&\qquad  - I_0 N_{s-T_s-1}^{\mathrm{in}}(n_{s-T_s}^{(\Delta t)}-r\Delta t)\,\mathds{1}_{\{s \ge T_s\}}.
\label{eq:K-rec-dt}
\end{aligned}\end{equation}
As with~\eqref{eq:K-rec}, this rewritten form is exact for $s>T_s$; at
$s=T_s$ the withdrawal is again the base cohort $B_0=N_0$ rather than an
instance of the general term, and is treated as such in the proof below.
Its explicit solution is found by adapting Proposition 3, readily providing the following.

\begin{proposition}[Quasi-logistic capital flow in discrete time with a constant time scale $\Delta t$]
For all $t=s\Delta t\ge 0$ (with index $s \in \mathbb{N}$ and $\Delta t \in (0,1]$), the solution $K_t^{(\Delta t)}$
can be written as
\begin{eqnarray}
K_t^{(\Delta t)} &= & K_0^{\text{pro}} (1+i\Delta t)^s\label{eq:K-disc-dt}\nonumber\\
                        & & +\,\,\,I_0N_0 \Big( T_s^{(\Delta t)} - T_{s-T_s}^{(\Delta t)}\,\mathds{1}_{\{s\ge T_s\}} \Big)\\
 T_s^{(\Delta t)} &  \equiv&   \Big( 1+ S_s^{(\Delta t)} \Big) (1+i \Delta t)^s\\
 S_s^{(\Delta t)} &  \equiv&  \sigma_\Delta \sum_{k=1}^{s}\left(\frac{1+n \Delta t}{1+i \Delta t}\right)^{k}
		\times \nonumber \\
	& & \qquad \qquad n_{k-1}^{(\Delta t)}(n_k^{(\Delta t)} - r \Delta t),\label{eq:S-disc-dt}
\end{eqnarray}
with $S_0^{(\Delta t)} \equiv 0 $, a constant
\begin{equation}
\sigma_\Delta= \frac{1} {\Bigl(1-\frac{N_0}{N}\Bigr) n\Delta t(1+n\Delta t)},
\label{eq:sigmaDelta}
\end{equation}
and growth rate
\begin{equation}
n^{(\Delta t)}_k = \frac{n\Delta t} {1+a(1+n\Delta t)^k}, \qquad a=\frac{N_0}{N-N_0}.
\label{eq:nDelta}
\end{equation}
\end{proposition}

The special case $\Delta t=1$ simply recovers Proposition 3, $K_t=K_t^{(1)}$. The asymptotic case $\Delta t\to 0$ will be shown in the next section to coincide with the analy\-tic solution for the continuous-time representation of the quasi-logistic model, i.e., $K(t)=\lim_{\Delta t\to 0}K_t^{(\Delta t)}$.

In Figure \ref{Fig1}, both the discrete model's closed-form solutions as well as the recursive solutions are shown for time steps $\Delta t = 1$ (corresponding to the model introduced in Sections~\ref{sec:pop-model} and~\ref{sec:cap-model}) and finer time steps (this Section, $\Delta t = 0.5$). In addition, the continuous-time solution (corresponding to the limit $\Delta t \to 0$ and formulated in the next section) coincides with the fine-grid limit, as expected.

\section{Continuous-time formulation}
\label{sec:continuous-time}

For completeness and benchmarking purposes, we also establish a closed-form continuous-time formulation of the quasi-logistic dynamics of population and capital. Accordingly, population and capital are modelled on the positive real time axis, \(t \in \mathbb{R}^{+}\).

\subsection{Population dynamics}

\subsubsection{Population evolution}

In the continuous-time limit $\Delta t \rightarrow 0$, we set $N^\mathrm{in}(t) = \lim_{\Delta t \to 0} N_t^{\mathrm{in}}$ for the cumulative population, and using its representation \eqref{Nt2} (with replaced quantities $n \mapsto n\Delta t$ and $t \mapsto s=\lfloor t/\Delta t \rfloor$), the active population \eqref{eq:prop-active-pop} becomes
\begin{eqnarray}
N(t) 	&=&N^\mathrm{in}(t)-N^\mathrm{out}(t) \label{eq:logistic-sol-cont1}\\
N^\mathrm{in}(t)	&=& N_0 (1+a) \frac{e^{n t}}{1+a e^{nt}} \label{eq:logistic-sol-cont2}\\
N^\mathrm{out}(t) 	&=&N^\mathrm{in}(t-T)\,\mathds{1}_{\{t \ge T\}}, \label{eq:logistic-sol-cont3}
\end{eqnarray}
with an initial number of investors $N_0=N(0)$, a cumulative population $N^\mathrm{in}(t)$ of entered investors, and a cumulative population $N^\mathrm{out}(t)$ of exited investors; the constants $a=1/c$ are as defined in Proposition 1, and hence $1+a=1/(1-N_0/N)$ or $N_0(1+a)=Na$.

Then, just before redemption by the first cohort, the number of active investors is $N^\mathrm{in}(T)$ and immediately after the exit of the first cohort the number of active investors is
\begin{equation}
N(T)=N^\mathrm{in}(T)-N_0=N_0 \frac{e^{nT}-1}{1+a e^{nT}}.
\end{equation} 
We can therefore equivalently express the number of active investors in the regime $t\ge T$ as, for example, 
\begin{eqnarray}
N(t) &=& N^\mathrm{in}(t)\frac{e^{nT}-1}{e^{nT}+ae^{nt}}\label{eq:Nt_sol}\\
& = & N(T)(1+a)\frac{e^{n(t-T)}}{1+ae^{n(t-T)}}\,\frac{1+ae^{nT}}{1+a e^{nt}}.
\end{eqnarray}
The birth flow \eqref{eq:B_t-def} becomes $\dot{N}^\text{in}(t) = \lim_{\Delta t \to 0} B_t = \lim_{\Delta t \to 0}$ 
$\big( N_s^{\mathrm{in}}-N_{s-1}^{\mathrm{in}} \big)/\Delta t$, and similarly the time-shifted death flow; they read:
\begin{eqnarray}
\dot{N}^\text{in}(t)&=&N_0(1+a)n\, \frac{e^{n t}}{(1+a e^{n t})^2} \label{eq:logistic-sol-dot2}\\
\dot{N}^\text{out}(t)&=&\dot{N}^\text{in}(t-T)\,\mathds{1}_{\{t\ge T\}}. \label{eq:logistic-sol-dot3}
\end{eqnarray}

The differential equation for the active population---which is the difference of two shifted logistic functions incorporating the effects of birth and death flows---can therefore be written in either of the following equivalent forms:
\begin{equation}\begin{aligned}
\dot{N}(t)&=\dot{N}^\text{in}(t)-\dot{N}^\text{out}(t) \label{eq:logistic-sol-dot1}\\
&=nN^\mathrm{in}(t)\left(1-\frac{1}{N}N^\mathrm{in}(t)\right)\\
&-nN^\mathrm{in}(t-T)\left(1-\frac{1}{N}N^\mathrm{in}(t-T)\right)\,\mathds{1}_{\{t \ge T\}}
\end{aligned}\end{equation}
This composite, bi-logistic differential equation admits the explicit solution given by \eqref{eq:logistic-sol-cont1}--\eqref{eq:logistic-sol-cont3}.

\subsubsection{Population peak time}

The condition $\dot{N}(t)=0$ applied to equations \eqref{eq:logistic-sol-dot2}--\eqref{eq:logistic-sol-dot1} provides the time for the extremum of the active population,
\begin{equation}
t_{N_{\mathrm{peak}}} = \frac{T}{2}+\frac{ \ln\left(\frac{N}{N_0}-1\right) }{n}.
\end{equation}
This is the continuous-time limit of the corresponding discrete-time expression \eqref{QLtNpeak}.

\subsubsection{Stopping time}

As in discrete time, a run ends when the active population has fallen to a small threshold $N_\star$, typically $0 < N_\star\lesssim 1$. In continuous time, the \emph{stopping time} $t_\star$ is defined by the condition
\begin{equation}
N(t_\star) = N_\star.
\end{equation}
Inverting $N(t)$ as given by equation \eqref{eq:Nt_sol} in the regime $t\ge T$ leads to a quadratic equation in $e^{n t}$, and solving for $t$ yields
\begin{equation}
t_\star \equiv t(N_\star) =\frac{1}{n}\ln \left( \frac{-B+\sqrt{B^2-4AC}}{2A} \right),
\label{eq:t-star}
\end{equation}
with
\begin{equation}\begin{aligned}
A &=\left( \frac{N_0}{N-N_0} \right)^2, \qquad C = e^{nT},\\
B &= \frac{N_0}{N-N_0}\frac{N}{N_\star}\left( 1+\frac{N_\star}{N} -\left( 1-\frac{N_\star}{N}\right)\,e^{nT} \right).
\end{aligned}\end{equation}

We note that this is the continuous-time limit of the corresponding discrete-time expression \eqref{eq:t-star-discrete}, simply with the replacement $(1+n)\mapsto e^n$.

\subsection{Capital dynamics}

\subsubsection{Capital evolution}

In continuous time, capital $K(t)$ evolves according to the ordinary differential equation (ODE)
\begin{equation} \dot{K}(t) = i\,K(t)+ I_0 \left( \dot{N}^\text{in}(t) - r N(t) - \dot{N}^\text{out}(t) \right), \label{eq:dotK-cont}
\end{equation}
where $iK(t)$ is the capital inflow rate generated by market capitalization and constitutes the homogeneous part of the dynamics. The term $I_0 \left( \dot{N}^\text{in}(t) - r N(t) - \dot{N}^\text{out}(t) \right)$ acts as an inhomogeneous forcing term describing external capital flows. Specifically, $I_0\dot N^{\mathrm{in}}(t)$ represents the positive capital inflow due to deposits, whereas $-I_0 r N(t)$ and $-I_0\dot N^{\mathrm{out}}(t)$ represent capital outflows associated with profit payments and withdrawals, respectively. The solution of the ODE is derived in~\ref{app:cont-formulas}, taking into account the two time regimes and the capital jump at $t=T$, leading to the following result.

\begin{proposition}[Quasi-logistic capital flow in continuous time] 
For all $t\ge 0$, the solution for $K(t)$ can be written as
\begin{eqnarray}
K(t)&=&K_0^{\text{pro}}e^{it} \nonumber\\
	& &\quad+\,\,\,I_0 N_0  \Bigl( T(t) - T(t-T)\,\mathds{1}_{\{t\ge T\}}\Bigr) \label{eq:K-cont}\\
 T(t)& \equiv &  \bigl( 1+S(t) \bigr) \,e^{it}\\
 S(t)& \equiv & \frac{1}{1-\frac{N_0}{N}}\Big( n\Phi_2(t)-r\Phi_1(t) \Big),\label{eq:S-cont}
\end{eqnarray}
with $S(0)\equiv 0$ and
\begin{equation}\begin{aligned}
\Phi_m(t)&=\frac{1}{n-i}\Bigl[ e^{(n-i)t}\,{}_2F_1\!\left(m,\lambda;1+\lambda;\mu(t)\right) \\
&\qquad  -{}_2F_1\!\left(m,\lambda;1+\lambda;\mu(0)\right) \Bigr],
\end{aligned}\end{equation}
where ${}_2F_1$ is the hypergeometric function and
\begin{equation}
\lambda=1-\frac{i}{n}, \qquad \mu(t)=-\frac{N_0}{N-N_0} e^{nt}.
\end{equation}
\end{proposition} 
As before, $\mathds{1}_{\{t\ge T\}}$ denotes the indicator function. The hypergeometric form requires that $i/n$ is not a positive integer; otherwise $\Phi_m$ is evaluated directly from its integral (\ref{app:cont-formulas}). This explicit solution for $K(t)$ has the same structure as the closed-form solution $K_t$ (eq. \ref{eq:K-disc}) in discrete time. More precisely, we observe numerically and prove analytically in \ref{app:Stlimit} the following.

\begin{theorem}
\label{thm:Stlimit}
The auxiliary summation formula $S_s^{(\Delta t)}$ in discrete time, defined in \eqref{eq:S-disc-dt}, converges in the continuous-time limit to the integral expression $S(t)$ in \eqref{eq:S-cont},
\begin{equation}
  S(t) = \lim_{\Delta t \to 0} S^{(\Delta t)}_{\lfloor t/\Delta t\rfloor}.
\end{equation}
\end{theorem}
Since $(1+i\Delta t)^{t/\Delta t}\to e^{it}$, the capital solution~\eqref{eq:K-disc-dt} then converges to~\eqref{eq:K-cont} as well.

\subsubsection{Comparison of the discrete and continuous models}

\label{sec:comparison-discrete-continuous}

The discrete-time and continuous-time formulations describe the same
underlying mechanism at different temporal resolutions. In the
discrete-time model, participant entries, profit payments, interest
accrual, and principal repayments occur at specified dates. The
continuous-time model provides the limiting description obtained when
the time step becomes arbitrarily small.

The size of the difference can be read off the simplest growth law,
\(x_{k+1}^{(\Delta t)}=(1+\alpha\Delta t)\,x_k^{(\Delta t)}\) with a
constant rate \(\alpha\). At physical time \(t=k\Delta t\),
\begin{equation}
\begin{aligned}
x^{(\Delta t)}(t)&=x_0\bigl(1+\alpha\Delta t\bigr)^{t/\Delta t}\\
&=x_0e^{\alpha t}\left[1-\frac{\alpha^2t}{2}\Delta t+O(\Delta t^2)\right],
\end{aligned}
\end{equation}
which converges to the continuous solution \(x_0e^{\alpha t}\) with an
error of first order in \(\Delta t\).

This calculation explains the small quantitative differences between
the discrete and continuous quasi-logistic models in
Figure~\ref{Fig1}: halving the time step from $\Delta t=1$ (dashed
lines) to $0.5$ (dot-dashed lines) roughly halves the distance of the
capital curves from the continuous ones (solid lines), as expected for
the Euler scaling, whose error is of first order in $\Delta t$. The factors
\(1+n\Delta t\), \(1+i\Delta t\) and the scaled payout terms, applied
at discrete dates, are replaced in the limit by the exponential
functions of the corresponding differential equations. The Euler-scaled factor \(1+\alpha\Delta t\) is not the exact factor
\((1+\alpha)^{\Delta t}\) of Section~\ref{sec:dt}; the two agree to first order in \(\Delta t\), and the
Euler-scaled one is used because it has the standard limit
\((1+\alpha\Delta t)^{t/\Delta t}\to e^{\alpha t}\).

The discrete model is therefore not an inaccurate version of the
continuous one but a different timing convention, in which
contributions, payouts, interest and redemptions occur at discrete
dates; for a fixed time step, the recursion and its closed form are
exact. In practice, it is often the more natural formulation, since
payments occur at periodic dates; the continuous model remains an
analytical benchmark.

\section{Solvency conditions for any recruitment path}
\label{sec:deficit}

This section answers the two questions posed at the outset: how much own
capital pays every participant in full, and how can the sponsor still
prosper? \emph{The answers hold for any recruitment path.} Sections~\ref{sec:discrete-time} and~\ref{sec:continuous-time}
describe recruitment by the logistic law, which makes the population and
the capital explicit. Real recruitment will follow this law at best
approximately, and a programme that admits the same number of
participants every year does not follow it at all. The conditions of this
section therefore use only the number of participants who enter at each
date, whatever its pattern; the logistic law returns only in examples.

Written in present value, the capital recursion~\eqref{eq:K-rec} turns
the questions into a few rules. Table~\ref{tab:rules} collects them, with
their amounts in the design of
Section~\ref{sec:app-design}; the symbols are defined and the rules
proved below. Section~\ref{sec:paths} compares the amounts for different
recruitment paths, and Section~\ref{sec:premium} covers varying market
returns.

\begin{table}[t]
\centering
\footnotesize
\setlength{\tabcolsep}{4pt}
\caption{Rules for the own capital: what the sponsor wants to ensure, the
amount that is enough, its value in CHF for the design of
Section~\ref{sec:app-design}, and its source. The programme without
end admits 50 participants a year, so that $\bar N=200$.}
\label{tab:rules}
\begin{tabular}{@{}L{0.47\linewidth}lrc@{}}
\toprule
Aim & Own capital & Design & Source\\
\midrule
Every payment is made; recruitment path known & $K^{\mathrm{req}}_{t_\star}$ & 193{,}700 & Cor.~\ref{cor:thresholds}\\\addlinespace[2pt]
Every deposit stays covered; recruitment path known & $G_{t_\star}$ & 194{,}200 & Cor.~\ref{cor:fullfunding}\\\addlinespace[2pt]
The same for any recruitment path & $gN$ & 228{,}500 & Cor.~\ref{cor:fullfunding}\\\addlinespace[2pt]
The same for any non-negative market returns as well; fixed premium $\rho$ & $\rho I_0TN$ & 240{,}000 & Cor.~\ref{cor:premium}\\\addlinespace[2pt]
Programme without end, at most $\bar N$ active & $(r/i-1)I_0\bar N$ & 300{,}000 & \eqref{eq:endowment}\\\addlinespace[2pt]
Own capital regains its initial amount within the run, which can be repeated without end & $K^{\mathrm{req}}_{t_\star}/(1-v^{t_\star})$ & 455{,}100 & \eqref{eq:green}\\
\bottomrule
\end{tabular}
\end{table}

\subsection{Discounted capital and the gift}
\label{sec:gift}
Let $B_t\ge0$ be an arbitrary sequence of
cohorts with active population $N_t$ as
in~\eqref{eq:prop-active-pop}, and let $v=(1+i)^{-1}$ be the discount
factor. Two quantities recur:
\begin{equation}
G_t=(r-i)\,I_0\sum_{s=1}^{t}v^sN_{s-1},\qquad
K_t^{\mathrm{req}}=G_t-I_0v^tN_t .
\label{eq:Kreq}
\end{equation}
$G_t$ is the gift to the participants so far, calculated as the present
value, at time $0$, of the spread $r-i$ paid on active deposits up to
time $t$: at each date $s$, the $N_{s-1}$ deposits held over the
preceding period receive the profit $rI_0$ but earn only $iI_0$ in the
pool. $K_t^{\mathrm{req}}$ deducts from $G_t$ the present value of
the principal that the pool still holds at $t$; it is the initially
required capital for horizon $t$. By Proposition~\ref{prop:deficit},
own capital of at least $K_t^{\mathrm{req}}$ keeps the pool's capital
non-negative at $t$, and own capital of at least $G_t$ keeps it at or
above the principal owed to the active participants. At the stopping
time, $K_{t_\star}^{\mathrm{req}}$ is the required capital of the whole
run (Corollary~\ref{cor:thresholds}).
\begin{proposition}[Discounted capital for any recruitment path]
\label{prop:deficit}
For any sequence of cohorts $B_t\ge0$ and any rates $r$ and $i$, the
discounted capital is the own capital less the initially required
capital,
\begin{equation}
v^tK_t=K_0^{\mathrm{pro}}-K_t^{\mathrm{req}},
\label{eq:deficit-pv}
\end{equation}
and the discounted capital in excess of the principal owed to the
active participants, whose negative is the pool's deficit, is the own
capital less the gift,
\begin{equation}
v^t\bigl(K_t-I_0N_t\bigr)=K_0^{\mathrm{pro}}-G_t.
\label{eq:deficit}
\end{equation}
Hence $K_t\ge0$ if and only if $K_0^{\mathrm{pro}}\ge K_t^{\mathrm{req}}$,
and $K_t\ge I_0N_t$ if and only if $K_0^{\mathrm{pro}}\ge G_t$.
\end{proposition}

\begin{proof}
Let $D_t=K_t-I_0N_t$. By~\eqref{eq:prop-active-pop},
$N_t-N_{t-1}=B_t-B_{t-T}$, with $B_u=0$ for $u<0$; inserting this and
$K_0=K_0^{\mathrm{pro}}+I_0N_0$ into~\eqref{eq:K-rec} gives
$D_t=(1+i)D_{t-1}-(r-i)I_0N_{t-1}$ with $D_0=K_0^{\mathrm{pro}}$.
Multiplying by $v^t$ gives $v^tD_t=v^{t-1}D_{t-1}-(r-i)I_0v^tN_{t-1}$,
and summing from $1$ to $t$ gives~\eqref{eq:deficit}. Adding $I_0v^tN_t$ gives~\eqref{eq:deficit-pv}.
\end{proof}

The same holds in continuous time. For any inflow with
$N^{\mathrm{out}}(t)=N^{\mathrm{in}}(t-T)$, \eqref{eq:dotK-cont} gives
\[
e^{-it}\bigl(K(t)-I_0N(t)\bigr)=K_0^{\mathrm{pro}}-(r-i)\,I_0\int_0^te^{-is}N(s)\,ds,
\]
so that the results below carry over with sums replaced by integrals and
$v^t$ by $e^{-it}$.

For logistic cohorts, \eqref{eq:deficit-pv} is the closed
form~\eqref{eq:K-disc} in present value: the summation in the proof
nets the deposits against their repayment and leaves the spread. Showing
the equivalence of~\eqref{eq:K-disc} and~\eqref{eq:deficit-pv} directly
is an instructive exercise; the key steps are the summation by parts
$\sum_{s=1}^{t}v^s(N_s-N_{s-1})=v^tN_t-N_0+i\sum_{s=1}^{t}v^sN_{s-1}$,
valid for any sequence, and the identity
$I_0N_0T_t=I_0N_t^{\mathrm{in}}-(r-i)I_0\sum_{s=1}^{t}(1+i)^{t-s}N_{s-1}^{\mathrm{in}}$
for the cumulative inflow, applied at $t$ and, for $t\ge T$, at $t-T$.

\paragraph{The sign of $r-i$}
If $r\le i$, the gift is not positive, $G_t\le0$,
and~\eqref{eq:deficit} gives $K_t-I_0N_t\ge(1+i)^tK_0^{\mathrm{pro}}\ge0$:
the pool covers the principal owed at all times without any own
capital. By~\eqref{eq:deficit-pv}, moreover,
$K_{t_\star}\ge(1+i)^{t_\star}K_0^{\mathrm{pro}}$, so that the promoter
earns at least the market return on its own capital, $i_\star\ge i$, a
green outcome; with $r<i$ the promoter earns the spread on the
deposits, as a bank does. A gift, and with it the need for own capital, arises only
for $r>i$, the case to which the corollaries below are addressed; they
are stated for $r\ge i$, where $G_t$ does not decrease with $t$.

\paragraph{How the lock-up time enters}
The gift in~\eqref{eq:Kreq} counts the spread date by date. Counted
participant by participant instead, the same payments show the lock-up time. By~\eqref{eq:prop-active-pop},
$N_{s-1}$ is the sum of the cohorts that entered at the $T$ dates
$s-T,\dots,s-1$, so that a participant of cohort $u$ receives the
spread $(r-i)I_0$ at the $T$ dates $u+1,\dots,u+T$. Up to $t$, cohort
$u$ has received $\min(T,t-u)$ of these payments, and regrouping the
sum in~\eqref{eq:Kreq} by cohorts gives
\begin{equation}
G_t=(r-i)\,I_0\sum_{u=0}^{t-1}a_{\min(T,\,t-u)}\,v^uB_u,
\label{eq:gift-cohorts}
\end{equation}
where the annuity factor $a_m=\sum_{k=1}^{m}v^k=(1-v^m)/i$ is the
present value of one unit paid at the end of each of $m$ periods
($a_m=m$ if $i=0$). For $t<T$ no cohort has completed its lock-up, and
every term is truncated; once $t\ge u+T$, cohort $u$ contributes its
full spread. For $r\ge i$, $G_t$ therefore grows with $t$ towards the
gift of the whole run, in which every cohort receives its full spread,
\begin{equation}
G_\infty=g\sum_{u\ge0}v^uB_u,\qquad g=(r-i)\,I_0\,a_T .
\label{eq:gift-bound}
\end{equation}
Here $g$ is the gift to one participant, valued at entry. It is also the
premium over par of a bond with face value $I_0$, coupon rate $r$ and
term $T$ at the market yield $i$: the deposit and $g$ together buy
exactly the payments promised to the participant. With the sign
reversed, the same formula gives the grant contained in a loan below the
market rate \citep{schmidt1964charity}. The lock-up time
enters the conditions below mainly through $a_T$, which is close to $T$
for small $i$, and further through the stopping time and the few
participants still active then.

\paragraph{The participant's view}
Invested in the market, the deposit would grow to $I_0(1+i)^T$. In the
scheme, the participant receives $rI_0$ at the end of each of the $T$
periods and can reinvest it at the market return; the payout of period
$k$ then earns interest for the remaining $T-k$ periods. Together with
the principal, this gives at maturity
$I_0+rI_0\sum_{k=1}^{T}(1+i)^{T-k}=I_0+rI_0\bigl((1+i)^T-1\bigr)/i$.
With $r=i$, this is the market value $I_0(1+i)^T$. The participant is
thus better off by
\[
(r-i)\,I_0\,\frac{(1+i)^T-1}{i}=g\,(1+i)^T
\]
at maturity, or by $g$ at entry: what the sponsor gives is exactly what
the participant gains, provided that every payment is made. In the
design of Section~\ref{sec:app-design}, this advantage is CHF~124 at
maturity for a deposit of CHF~1000.

\subsection{Full funding}
\label{sec:fullfunding}
\begin{corollary}[Full funding]
\label{cor:fullfunding}
Let $r\ge i$. For any horizon $\tau\ge0$, the pool is fully funded up
to $\tau$, $K_t\ge I_0N_t$ for all $\tau\ge t\ge0$, if and only if
$K_0^{\mathrm{pro}}\ge G_\tau$. In particular, at $\tau=t_\star$, the
pool is fully funded throughout a run if and only if
\begin{equation}
K_0^{\mathrm{pro}}\ \ge\ G_{t_\star}.
\label{eq:full-funding}
\end{equation}
If $i\ge0$ and at most $N$ participants enter in total, then, for every
recruitment path, it suffices that
\begin{equation}
K_0^{\mathrm{pro}}\ \ge\ gN,\qquad g=(r-i)\,I_0\,a_T .
\label{eq:gN}
\end{equation}
\end{corollary}

\begin{proof}
As $G_t$ does not decrease with $t$, the condition
$K_0^{\mathrm{pro}}\ge G_t$ of Proposition~\ref{prop:deficit} holds for
all $t\le\tau$ if and only if it holds at $\tau$; $\tau=t_\star$,
the end of a run, gives~\eqref{eq:full-funding}. By~\eqref{eq:gift-bound}
and $v^u\le1$, $G_\tau\le G_\infty\le gN$ for every $\tau$.
\end{proof}

We call~\eqref{eq:full-funding} the full-funding rule: if the own
capital covers at the outset the gift, the present value of everything
promised above the market return, then all active participants could be
repaid at any time, and a single check at the horizon suffices. The
premiums still to come are covered as well: by~\eqref{eq:deficit}, the
pool holds, beyond the principal, at least
$(1+i)^t(G_{t_\star}-G_t)$, their value at $t$.
Moreover, $K_t-I_0B_t\ge I_0(N_t-B_t)\ge0$: every payment can be made
before the new deposits of the same date arrive, so that no payment
depends on new entrants.

\paragraph{The simplest rule: $g$ per participant}
For planning, \eqref{eq:gN} needs only the contract and the size of the
group: the sponsor sets $g$ aside for each of the $N$ members. This
removes the uptake as a source of risk, and it is exact if everyone
enters at launch. What the recruitment model adds is the timing: when
entries are spread over time, the own capital earns interest before it
is needed, which lowers the requirement by 15\% in the design of
Section~\ref{sec:app-design}. If the entries are known in advance, $G_\infty$ is
enough; it exceeds $G_{t_\star}$ by less than 0.1\% in the cases of
Figure~\ref{Fig1} and Section~\ref{sec:app-design}. After launch, the rule becomes a ledger:
the own capital earns $i$, $g$ is set aside for each participant at
entry, and new participants are admitted only as long as the balance
lasts. The pool then stays fully funded without any forecast of the uptake. In the terms of pension funding
\citep{trowbridge1952,bowers1976dynamics}, the ledger is initial funding:
the benefit is paid for in full at entry, not out of later
deposits, as under pay-as-you-go financing. The rules~\eqref{eq:full-funding}
and~\eqref{eq:gN} go further and set the money aside for future entrants
as well.

\subsection{Capital thresholds of a run}
\label{sec:thresholds}
\begin{corollary}[Capital thresholds of a run]
\label{cor:thresholds}
Let $r\ge i\ge0$, and let $t_\star$ be the stopping time, with $N_t\ge
N_{t_\star}$ for all $t_\star\ge t\ge0$. The final capital of the run is
\begin{equation}
K_{t_\star}=(1+i)^{t_\star}\bigl(K_0^{\mathrm{pro}}-K^{\mathrm{req}}_{t_\star}\bigr),
\label{eq:final-capital}
\end{equation}
and the discounted capital is lowest at the stopping time,
$v^tK_t\ge v^{t_\star}K_{t_\star}$ for all $t_\star\ge t\ge0$. The run
therefore meets every payment when due, $K_t\ge0$ for all
$t_\star\ge t\ge0$, if and only if $K_{t_\star}\ge0$, that is, if and
only if
\begin{equation}
K_0^{\mathrm{pro}}\ \ge\ K^{\mathrm{req}}_{t_\star}.
\label{eq:solvency}
\end{equation}
For $i>0$, the outcome is green if
\begin{equation}
K_0^{\mathrm{pro}}\ >\ \frac{K^{\mathrm{req}}_{t_\star}}{1-v^{t_\star}},
\label{eq:green}
\end{equation}
orange if
$K^{\mathrm{req}}_{t_\star}\le K_0^{\mathrm{pro}}\le K^{\mathrm{req}}_{t_\star}/(1-v^{t_\star})$,
and red if $K_0^{\mathrm{pro}}<K^{\mathrm{req}}_{t_\star}$.
\end{corollary}

\begin{proof}
The final capital~\eqref{eq:final-capital} is~\eqref{eq:deficit-pv}
at $t=t_\star$. For $t\le t_\star$, $G_t\le G_{t_\star}$ and
$v^tN_t\ge v^{t_\star}N_{t_\star}$, so that $K_t^{\mathrm{req}}\le
K_{t_\star}^{\mathrm{req}}$, and~\eqref{eq:deficit-pv} gives
$v^tK_t\ge v^{t_\star}K_{t_\star}$. Finally,
$K_{t_\star}>K_0^{\mathrm{pro}}$ if and only if
$K_0^{\mathrm{pro}}(1-v^{t_\star})>K^{\mathrm{req}}_{t_\star}$.
\end{proof}

\paragraph{Solvency rule and final capital}
With $t_\star$ the first date at which $N_t<N_\star$,
\eqref{eq:final-capital} is~\eqref{eq:K-disc} at that date. The required capital $K^{\mathrm{req}}_{t_\star}$ depends on the run,
not on $K_0^{\mathrm{pro}}$; it turns the condition $K_{t_\star}\ge0$ on the outcome into a condition
on the own capital, the solvency rule~\eqref{eq:solvency}, which can be
checked before the run starts. A single check at the end suffices,
because the discounted capital is lowest there. In economic terms, the
solvency rule is the pool's intertemporal budget constraint over a run,
the finite-horizon counterpart of the no-Ponzi-game condition
\citep{oconnell1988rational}: in
present value, the own capital and the deposits cover all payments.
Since $G_{t_\star}=K^{\mathrm{req}}_{t_\star}+I_0v^{t_\star}N_{t_\star}$, the
full-funding rule is the stricter of the two and implies the solvency
rule, but the bounds differ by less than one deposit: the full-funding
rule keeps every deposit covered at every date, while the solvency rule
ensures that each payment can be made when it falls due. The final
capital~\eqref{eq:final-capital}, the residual capital of the
traffic-light classification in Section~\ref{sec:traffic-light}, prices
the run: the sponsor ends with $(1+i)^{t_\star}K_0^{\mathrm{pro}}$, what
its own capital would have earned at the market return, less
$(1+i)^{t_\star}K^{\mathrm{req}}_{t_\star}$. $K^{\mathrm{req}}_{t_\star}$ is thus the cost of
the run to the sponsor in present value, and the colours compare this
cost with the capital: green means that the market return on the
capital over the run exceeds the gift, orange that the gift uses up
part of the capital, and red that the capital cannot pay for the gift.
With $r>i$, $K^{\mathrm{req}}_{t_\star}$ is positive for any scheme with more
than a negligible number of participants, so that a scheme without own
capital ends red: timing cannot replace own capital, it only determines
how much is needed. For the four cases of Figure~\ref{Fig1}, in the
discrete model with $\Delta t=1$ and $N_\star=0.99$ ($t_\star=113$, 116,
119 and 121) and with $K_0^{\mathrm{pro}}=100$, the required capital is
$K^{\mathrm{req}}_{t_\star}\approx61$, 75, 89 and 103 for $T=4$, 5, 6 and 7,
almost exactly proportional to the annuity factor $a_T$, as
\eqref{eq:gift-bound} suggests, and
the green threshold $K^{\mathrm{req}}_{t_\star}/(1-v^{t_\star})\approx63$, 78, 92
and 106. The first three cases are therefore green; for $T=7$ the
capital turns negative before $t_\star$, a red outcome.

\paragraph{Capital to pay, time to prosper}
This answers both questions. Own capital of
$K^{\mathrm{req}}_{t_\star}$ pays every participant in full, and by
Corollary~\ref{cor:fullfunding} it never exceeds $gN$, whatever the
recruitment path. With more than this amount, prospering is only a matter
of time. Each deposit costs the sponsor the spread only while it is held,
the bounded group limits the total, and after the run no further spread
accrues, whereas the own capital keeps earning. Invested at the market
return, the final capital~\eqref{eq:final-capital} grows to
$(1+i)^{\tau}(K_0^{\mathrm{pro}}-K^{\mathrm{req}}_{t_\star})$ by any date
$\tau\ge t_\star$, which exceeds the initial amount $K_0^{\mathrm{pro}}$
as soon as
\begin{equation}
\tau\ >\ \frac{1}{\ln(1+i)}\,\ln\frac{K_0^{\mathrm{pro}}}{K_0^{\mathrm{pro}}-K^{\mathrm{req}}_{t_\star}}.
\label{eq:recovery}
\end{equation}
The green threshold~\eqref{eq:green} is the own capital with which this
date falls within the run, so that the next run can start with
undiminished capital (Section~\ref{sec:standing}). The time depends only on the market return and on the ratio of own to
required capital. With twice the required capital, it is the time in
which money doubles in the market, 35 years at $2\%$; with own capital of
$gN$, just enough for any uptake, it is about 95 years in the design of
Section~\ref{sec:app-design}. Time does the rest, but it can take long.

Three qualifications apply. First, to prosper is not to gain from the
scheme: for $K^{\mathrm{req}}_{t_\star}>0$, the sponsor always ends with less than by investing in the market
alone, and the difference is the cost of the gift. Second, the amounts
are nominal. To preserve the purchasing power of the own capital at a
rate of inflation $\pi<i$, $v^{t_\star}$ in~\eqref{eq:green} is replaced
by $\bigl((1+\pi)v\bigr)^{t_\star}$; in the design, $\pi=1\%$ raises the
green threshold to about CHF~803{,}500. Third, the market return is
taken to be safe; with risky investments, waiting does not guarantee
that the capital recovers. From the record of 39 developed countries,
\citet{anarkulova2022stocks} put the probability that a buy-and-hold
investment in the broad stock index of the investor's own country has
lost purchasing power after 30 years at 12\%.

\paragraph{Who bears a red outcome}
A red outcome does not show at once. Once the gift $G_t$ exceeds the
own capital, the pool runs a deficit: it holds less than it owes
(Corollary~\ref{cor:fullfunding}), and earlier participants are paid
partly out of later participants' deposits; while deposits keep coming
in, the cash position stays positive and hides the shortfall. The
warning sign is therefore $K_t<I_0N_t$, not a lack of cash; in the
red case of Section~\ref{sec:app-design} it appears six years before the
first missed payment. When
recruitment declines, repayments exceed new deposits, the capital turns
negative (Corollary~\ref{cor:thresholds}), and the loss falls on the
last participants, whose deposits fall due after the default, while the
earlier ones are paid in full, as in pay-as-you-go financing. This
assumes that payments are met in order of due date; the model carries
the deficit forward at the market rate, so that $-K_{t_\star}$ includes
interest.  

\subsection{Standing programmes and repeated runs}
\label{sec:standing}
\paragraph{Endowment and admission cap}
Some programmes never end, because new participants keep entering. Let
$r\ge i>0$, and let at most $\bar N$ participants be active at any time,
$N_t\le\bar N$ for all $t$. For every $t$, then,
$G_t\le(r-i)I_0\bar N\sum_{s\ge1}v^s=(r/i-1)I_0\bar N$, and
Corollary~\ref{cor:fullfunding}, applied to every horizon, shows that
own capital of
\begin{equation}
K_0^{\mathrm{pro}}\ \ge\ \Bigl(\frac{r}{i}-1\Bigr)I_0\bar N
\label{eq:endowment}
\end{equation}
keeps the pool fully funded at all times. Here $\bar N$ bounds the
participants active at the same time, not their total $N$ as in
Corollary~\ref{cor:fullfunding}, so that $\bar N\le N$. Each active deposit
needs $r/i-1$ times its amount in own capital. This is the cost of a
place that is refilled whenever it becomes free: the sponsor then gives
$g$ again every $T$ periods, and these gifts have the present value
$g(1+v^T+v^{2T}+\cdots)=g/(1-v^T)=(r/i-1)I_0$. Written as
$iK_0^{\mathrm{pro}}\ge(r-i)I_0\bar N$, the condition says that the
market return on the own capital pays the spread on $\bar N$ deposits in
every period. \citet{trowbridge1952} calls this complete funding: the
interest on the fund pays all benefits. It is also the rule for
endowments, to spend no more than can be sustained indefinitely
\citep{tobin1974endowment}. Read as an
admission cap, $\bar N=K_0^{\mathrm{pro}}/((r/i-1)I_0)$ keeps a
programme fully funded indefinitely.

The natural case is a standing programme that admits the same number of
participants in every period, $B_t=N_0$, such as each year's
apprentices. From date $T-1$ on, as many participants leave as enter,
and $\bar N=TN_0$ are active. Such a programme has no stopping time and
lies outside the logistic law, whose cumulative inflow is bounded (for
$n=0$, nobody enters after the first cohort).

\paragraph{Growing programmes}
The endowment pays for deposits that do not grow. If the deposits held
grow at a rate $\mu$ per period, for example because new deposits are
adjusted for inflation, so that $\bar N$ is replaced by
$\bar N(1+\mu)^t$, the sum above becomes
$\sum_{s\ge1}(1+\mu)^{s-1}v^s=1/(i-\mu)$, and the own capital needed
rises from $(r/i-1)I_0\bar N$ to $\frac{r-i}{i-\mu}I_0\bar N$ for $\mu<i$. In the standing programme of Section~\ref{sec:app-design},
growth of $1\%$ a year doubles it, from CHF~300{,}000 to
CHF~600{,}000. For $r>i$ and $\mu\ge i$, no finite own capital keeps the programme fully funded. If the deposits grew faster than the payout rate $r$
forever, the pool could meet all payments from new deposits, as a
government can roll over its debt when growth exceeds the interest rate
\citep{abel2025deficits}; but it would not be fully funded, and a bounded
group cannot sustain such growth.

\paragraph{Repeated runs}
Let $r\ge i>0$ and $K^{\mathrm{req}}_{t_\star}>0$, and let the run of
Corollary~\ref{cor:thresholds} be repeated with the same parameters,
each run starting with the final capital of the previous one.
By~\eqref{eq:final-capital}, the capital at the start of run $k+1$ is
$K^{(k+1)}=(1+i)^{t_\star}\bigl(K^{(k)}-K^{\mathrm{req}}_{t_\star}\bigr)$, with
$K^{(1)}=K_0^{\mathrm{pro}}$. The fixed point of this recursion is the
green threshold, $K^{*}=K^{\mathrm{req}}_{t_\star}/(1-v^{t_\star})$, and
$K^{(k)}-K^{*}=(1+i)^{(k-1)t_\star}(K_0^{\mathrm{pro}}-K^{*})$. For
$K_0^{\mathrm{pro}}\ge K^{*}$, the capital never falls below $K^{*}$, and
the runs can be repeated indefinitely; for $K_0^{\mathrm{pro}}<K^{*}$, it
falls from run to run, and a red run follows after finitely many orange
ones. The green threshold is thus exactly the capital whose market
return over one run pays for that run's gift, the counterpart for runs
of the endowment~\eqref{eq:endowment}. If the parameters change from run
to run, the conditions apply run by run; Figure~8 of \citet{Par2602}
shows such a sequence.

\subsection{Comparison of recruitment paths}
\label{sec:paths}
\begin{table}[t]
\centering
\footnotesize
\setlength{\tabcolsep}{4pt}
\caption{Own capital in CHF for one contract under different recruitment
paths ($I_0=\mathrm{CHF}\,1000$, $T=4$ years, $r=5\%$, $i=2\%$; 2000
participants in total, except in the last row). Green threshold: the own
capital that is back at its initial amount when the run ends, and,
in the last column, in year 28. Last row: the own capital that keeps the
pool fully funded at all times, and the
endowment~\eqref{eq:endowment}, which is itself preserved.}
\label{tab:paths}
\begin{tabular}{@{}L{0.34\linewidth}rrrr@{}}
\toprule
Recruitment path & $t_\star$ & Required & \multicolumn{2}{c@{}}{Green threshold}\\
 & & capital & at $t_\star$ & in year 28\\
\midrule
2000 at launch & 4 & 228{,}500 & 3{,}000{,}000 & 536{,}800\\\addlinespace[1pt]
1000 at launch, then 100 a year for 10 years & 14 & 216{,}800 & 895{,}600 & 509{,}500\\\addlinespace[1pt]
Logistic, $N_0=50$, $n=0.6$ & 28 & 193{,}700 & 455{,}100 & 455{,}100\\\addlinespace[1pt]
100 a year for 20 years & 23 & 190{,}500 & 520{,}800 & 447{,}600\\\addlinespace[1pt]
20 a year for 10 years, then 360 a year for 5 years & 18 & 183{,}100 & 610{,}700 & 430{,}200\\\addlinespace[3pt]
50 a year without end & -- & 291{,}300 & 300{,}000 & --\\
\bottomrule
\end{tabular}
\end{table}
Table~\ref{tab:paths} applies the conditions to one contract, that of
the design in Section~\ref{sec:app-design}, under different recruitment
paths. If 2000 participants enter in total, $gN\approx$ CHF~228{,}500 is
enough in every case, by~\eqref{eq:gN}. The required
capital stays within 20\% of this amount: it is highest if everyone
enters at launch, and lower the later the participants enter, because
the own capital earns interest in the meantime. The green threshold
at $t_\star$ varies by a factor of more than six, but mainly because the
runs end at different dates, while the final capital of a short run goes
on earning afterwards. At a common date, here year 28, the thresholds
differ by only about 25\%. The amount needed, whether to meet every
payment or to have the capital back by a given date, therefore depends
little on the recruitment path; for the second purpose, it depends much
more on the date~\eqref{eq:recovery}.

\subsection{Varying market returns and a fixed premium}
\label{sec:premium}
If the market return changes over time, the proof of
Proposition~\ref{prop:deficit} applies with $i_t$ in place of $i$, and
$(r-i)v^s$ in~\eqref{eq:Kreq} becomes
$(r-i_s)\prod_{u=1}^{s}(1+i_u)^{-1}$. A sponsor who commits to a fixed
$r$ therefore bears interest-rate risk: a fall in the market return
after launch raises the capital required. For non-negative returns, the
risk disappears if the sponsor fixes the premium instead of the rate.

\begin{corollary}[Fixed premium]
\label{cor:premium}
Let the payout rate be $r_t=i_t+\rho$, with a fixed premium $\rho\ge0$
over a market return $i_t\ge0$, and let at most $N$ participants enter in
total. If $K_0^{\mathrm{pro}}\ge\rho I_0TN$, then the pool is fully
funded at all times, for every recruitment path and every path of the
market return.
\end{corollary}

\begin{proof}
As in the proof of Proposition~\ref{prop:deficit}, $D_t=K_t-I_0N_t$
satisfies $D_t=(1+i_t)D_{t-1}-\rho I_0N_{t-1}$. With
$d_t=\prod_{u=1}^{t}(1+i_u)^{-1}\le1$, summation gives
$d_tD_t=K_0^{\mathrm{pro}}-\rho I_0\sum_{s=1}^{t}d_sN_{s-1}\ge
K_0^{\mathrm{pro}}-\rho I_0TN$, since each participant is counted in at
most $T$ of the $N_{s-1}$.
\end{proof}

The amount per participant, $\rho I_0T$, is the sum of the premium
payments; it is slightly larger than $g$, which discounts them. The participants need
not bear the fluctuations of $i_t$: the rate of each cohort can be fixed
at entry, as the market yield for $T$ periods plus $\rho$, with its
deposits invested in bonds of that yield and term. The own capital then
pays only the premium, and the same bound holds.

\subsection{Scope and limits}
\label{sec:scope}
The recruitment path is not the only element that is free. For deposits
of any size and holding
period, and promised payments $C_t$ of any form,
Proposition~\ref{prop:deficit} holds with $I_0N_t$ replaced by the
principal held, $P_t$, and $(r-i)I_0N_{s-1}$ in $G_t$ replaced by
$C_s-iP_{s-1}$; the capital needed is then the present value of the
promised payments net of the market return on the principal held. Administration costs can be included in $C_t$, and losses on the
invested assets are negative $i_t$; both
raise the capital required. All conditions presuppose that the own
capital is legally set aside for the participants, for example in a
foundation.
Early withdrawal at par does not endanger a fully funded pool, as long
as the assets can be sold without loss: it only ends the gift to that participant sooner.

\section{Prospective application and demarcations}
\label{sec:applications}
\begin{figure*}[t]
\centering
\includegraphics[width=\textwidth]{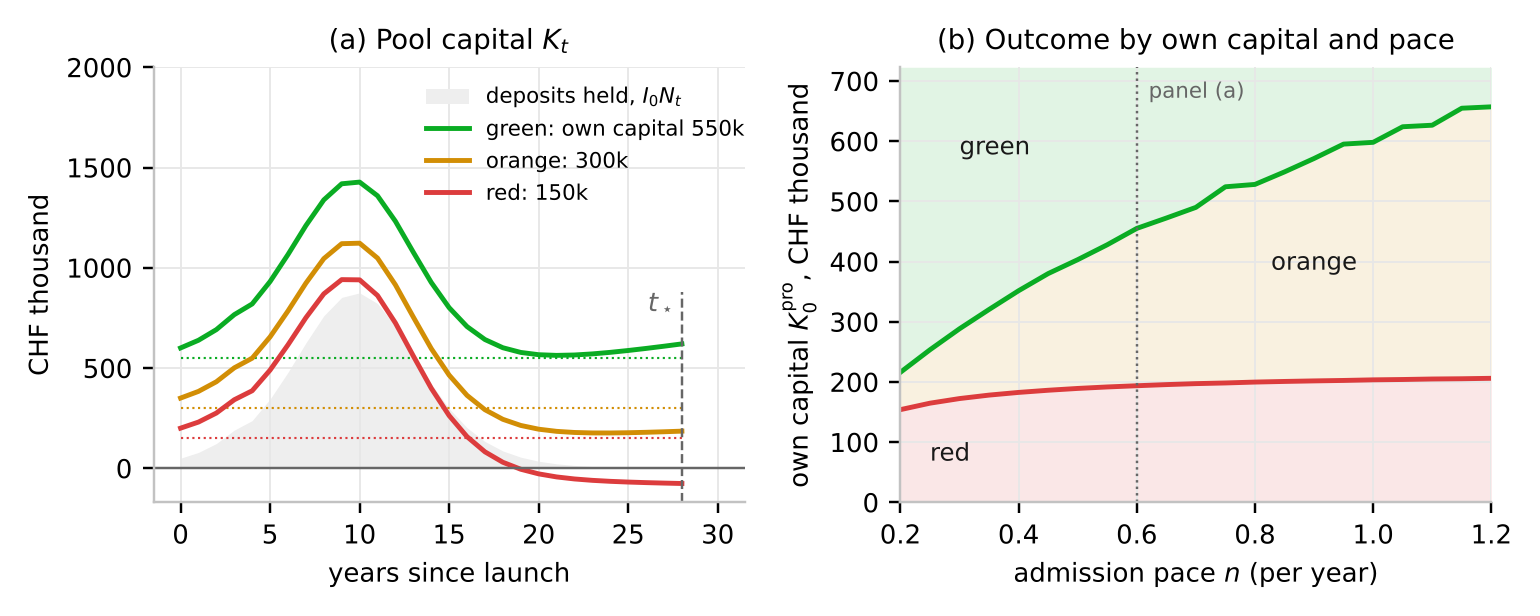}
\caption{Sponsored fixed-rate savings (Section~\ref{sec:app-design};
parameters as in Table~\ref{tab:design}). (a) The pool's capital $K_t$ for own capital of CHF 550{,}000
(green), 300{,}000 (orange) and 150{,}000 (red), with the own capital
as dotted horizontal lines and the stopping time $t_\star=28$ as a
dashed vertical line; the grey area shows the deposits held, $I_0N_t$,
and below zero the red curve is a deficit carried at the market rate. (b) The outcome by
own capital $K_0^{\mathrm{pro}}$ and admission pace $n$: the lower curve
is the required capital $K^{\mathrm{req}}_{t_\star}$ (solvency
rule~\eqref{eq:solvency}), the upper curve the green threshold
$K^{\mathrm{req}}_{t_\star}/(1-v^{t_\star})$; the steps in the upper
curve reflect the integer stopping time. The case $n=0.6$ (dotted line) corresponds to panel~(a). Slower
paces are omitted: below $n\approx0.11$ a run lasts more than a century.}
\label{fig:design}
\end{figure*}

\begin{table*}[t]
\centering
\footnotesize
\setlength{\tabcolsep}{4pt}
\caption{The design of Section~\ref{sec:app-design} in model terms,
with the illustrative values used in the text and in
Figure~\ref{fig:design}; one period is one year.}
\label{tab:design}
\begin{tabular}{@{}lL{0.17\textwidth}L{0.13\textwidth}@{\hspace{14pt}}lL{0.20\textwidth}L{0.24\textwidth}@{}}
\toprule
Model & Design & Illustration & Model & Design & Illustration\\
\midrule
$N$ & eligible group & 2000 participants & $r$ & rate paid: market return plus premium & 5\% a year (premium $\rho=3$ points)\\
$N_0$ & first admission round & 50 & $i$ & sponsor's market return & 2\% a year\\
$n$ & admission pace & 0.6 a year & $K_0^{\mathrm{pro}}$ & sponsor's own capital & green above about CHF 455{,}100; red below about CHF 193{,}700\\
$T$ & term of the certificate & 4 years & $t_{N,\mathrm{peak}}$ & peak of deposits held & 10 years\\
$I_0$ & single deposit & CHF 1000 & $t_\star$ & wind-down, $N_t<N_\star=0.99$ & 28 years\\
\bottomrule
\end{tabular}
\end{table*}


In the quasi-logistic population--capital model, a promoter commits
capital of its own, admits participants from a bounded pool for a common holding period,
pays them fixed profits that may exceed the market return, and repays
their principal when they leave. For $r>i$, the promoter then acts as a sponsor who forgoes part of the
market return on its capital in favour of the participants. The model thereby
suggests a philanthropic route that differs from an outright gift: a
subsidy on savings the participants make themselves, funded by capital
that, in a green outcome, is preserved for the next round. Financially,
it is worth a gift of $g$ to each participant at entry
(Section~\ref{sec:gift}); whether tying the gift to saving changes
behaviour is an empirical question. In a field experiment, a subsidy
raised retirement saving more when it was offered as a matching
contribution than as a tax credit of the same value \citep{saez2009details}.

This section presents a prospective application of the model, a
sponsored savings design worked out with illustrative numbers
(Section~\ref{sec:app-design}), and demarcates the model
from existing arrangements (Section~\ref{sec:app-surplus}). It
identifies correspondences and
documented instances but does not calibrate the model to data. The logistic law is
the standard description of adoption in a bounded population
\citep{fisher1971technological,marchetti1979transition,meyer1994bilogistic};
whether it describes recruitment in a given setting is an empirical
question left open here. The answer matters for the closed forms, not
for the conditions of Section~\ref{sec:deficit}, which hold for any
recruitment path.

Two layers of the model should be distinguished. The population layer
-- logistic recruitment from a bounded pool, one entry per participant,
cohorts with a common holding period $T$, and the resulting peak and
stopping times -- carries over to any arrangement with these features. The capital layer
is informative only where a residual claimant -- the promoter or
sponsor with endowment $K_0^{\mathrm{pro}}$ -- owes participants
payments $r$ other than the realized return $i$.
Where all realized returns are passed on, $r=i$, the promoter's
capital simply compounds at $i$
(Proposition~\ref{prop:deficit}), and the traffic-light
classification carries no information. We call an arrangement a direct
application if both layers apply with the model's contract: a single
deposit $I_0$, a fixed payment $rI_0$ in every period, repayment after
$T$ periods, and a residual claimant who invests at $i$; the closed
forms and Corollaries~\ref{cor:fullfunding}--\ref{cor:premium} then apply without adjustment.
Where only the capital layer applies, Proposition~\ref{prop:deficit}
still decides the outcome, in the general form noted in
Section~\ref{sec:scope}, but the closed forms do not; where
only the population layer applies, the model describes participation,
not solvency. Table~\ref{tab:demarcation} classifies the arrangements
discussed in this section.

\subsection{A prospective application: sponsored savings}
\label{sec:app-design}
\begin{table*}[t]
\centering
\footnotesize
\setlength{\tabcolsep}{4pt}
\caption{Prospective application and demarcations in Section~\ref{sec:applications}; the
arrangements are examples, not a survey.
Capital layer: a residual claimant owes payments other than the realized
return. Population layer: recruitment from a bounded pool,
one entry per participant, common holding period.}
\label{tab:demarcation}
\begin{tabular}{@{}L{0.23\textwidth}L{0.18\textwidth}L{0.21\textwidth}L{0.31\textwidth}@{}}
\toprule
Arrangement & Capital layer & Population layer & Relation to the model\\
\midrule
\multicolumn{4}{@{}l}{\emph{Prospective application (Section~\ref{sec:app-design})}}\\\addlinespace[1pt]
Sponsored savings design & yes: the sponsor & planned: eligible group, one certificate each & would be a direct application; green, orange or red by own capital\\\addlinespace[3pt]
\multicolumn{4}{@{}l}{\emph{Prospective philanthropic variants (Section~\ref{sec:app-surplus})}}\\\addlinespace[1pt]
Education, housing or start-up savings & yes: the sponsor & eligible group & would be direct applications\\\addlinespace[1pt]
Premium on cooperative deposits & yes: the sponsor, for the premium & members & full-funding rule for the gift\\\addlinespace[1pt]
Prize-linked or community deposits & yes: the sponsor & eligible group & general form of Proposition~\ref{prop:deficit}\\\addlinespace[3pt]
\multicolumn{4}{@{}l}{\emph{Demarcation: sponsored savings (Section~\ref{sec:app-surplus})}}\\\addlinespace[1pt]
Staff savings (Switzerland) & yes: the employer & staff of a firm & direct application possible; existing staff rates variable and revocable\\\addlinespace[1pt]
Employer contributions (Germany) & no pooled capital & -- & the transfer only\\\addlinespace[1pt]
Help to Save (UK) & yes: the government & eligible group, four-year account & partial: instalments, bonuses, withdrawals; general form of Proposition~\ref{prop:deficit}\\\addlinespace[1pt]
Grants and endowments & yes: the foundation & no deposits & funding logic only\\\addlinespace[3pt]
\multicolumn{4}{@{}l}{\emph{Demarcation: other pooled arrangements (Section~\ref{sec:app-surplus})}}\\\addlinespace[1pt]
Fixed-rate deposits & yes: the bank & open market & the contract only; $r<i$: green\\\addlinespace[1pt]
Stanford International Bank CDs & yes: the promoter & not established & red, as documented\\\addlinespace[1pt]
ROSCAs, pass-through lending, lock-up funds & no: $r=i$ or no residual claimant & re-entry; minimum term for funds & population layer only\\\addlinespace[1pt]
Pay-as-you-go social security & little capital; the state & no bounded pool; demographic humps & delayed redemption only\\\addlinespace[1pt]
Funded pensions with a minimum rate & yes: the pension fund & open entry & general form of Proposition~\ref{prop:deficit}; full funding: coverage ratio $\ge100\%$ of account balances\\
\bottomrule
\end{tabular}
\end{table*}
\begin{table}[!b]
\centering
\footnotesize
\setlength{\tabcolsep}{4pt}
\caption{Too little own capital in the design: first year in which the
pool holds less than the deposits it owes, first year with a missed
payment, participants affected, and deficit at $t_\star$ (the last two rounded). Middle row:
sponsor who plans with $i=3\%$ instead of $2\%$.}
\label{tab:hidden}
\begin{tabular}{@{}rcccr@{}}
\toprule
Own capital & Shortfall & Payment & Participants & Deficit\\
(CHF) & from year & missed in year & affected & (CHF)\\
\midrule
150{,}000 & 13 & 19 & 100 & 76{,}000\\
117{,}000 & 11 & 18 & 160 & 134{,}000\\
0 & 1 & 16 & 360 & 337{,}000\\
\bottomrule
\end{tabular}
\end{table}
A sponsor -- a foundation, a municipality or an employer -- offers each
member of a bounded group, such as the apprentices of a region or the
staff of a firm, one savings certificate: a single deposit $I_0$ for
$T$ years, interest at a rate fixed at entry, the market yield plus a
premium of, say, three percentage points, and repayment at maturity. The
design has not been implemented; it is a proposal, worked out here with
illustrative numbers. For a constant market return $i$, its contract is
the model's own with $r=i+\rho$, so it would be a direct application:
every element of the contract is an element of the model
(Table~\ref{tab:design}), and the closed forms and
Corollaries~\ref{cor:fullfunding}--\ref{cor:premium} apply without adjustment. The premium
$\rho=r-i$ is a deliberate transfer funded by the sponsor's own capital
$K_0^{\mathrm{pro}}$, and the population layer is a plan rather than a
hypothesis: the sponsor sets $N$ through eligibility, can steer $n$
through admission windows, and can test the plan against slower or
faster uptake. The two inputs the sponsor does not control are the
uptake and the market return. For the uptake,
Corollary~\ref{cor:fullfunding} gives a condition that covers every
case, even if the safe premium leads everyone to enter at once, and the ledger of Section~\ref{sec:fullfunding} a rule for
admissions; for the market return, fixing the premium and investing the
deposits to match removes the interest-rate risk
(Section~\ref{sec:premium}). Where taking deposits from the public requires a banking
licence, the sponsor can leave the deposits with a bank and fund only
the premium (Section~\ref{sec:app-surplus}).

Before launch, the closed forms give the peak of the sponsor's
exposure, the date at which the programme winds down, and,
from Corollary~\ref{cor:thresholds}, the own capital that separates
the outcomes. As an illustration, take $N=2000$ participants, a first
cohort of $N_0=50$, recruitment at $n=0.6$ a year,
$I_0=\mathrm{CHF}\,1000$, $T=4$ years, and a market return of $i=2\%$ a
year, so that $r=5\%$. Deposits
held peak after 10 years at about CHF~875{,}000, and the programme
winds down after 28 years, when the last late entrants leave. The gift
to the participants is worth $G_{t_\star}\approx$ CHF~194{,}200 in
present value, against a nominal spread of CHF~240{,}000 (3\% of
CHF~1000 for four years to each of 2000 participants); net of the
principal still held at the end, it costs the sponsor
$K^{\mathrm{req}}_{t_\star}\approx$ CHF~193{,}700. Own capital then decides between three cases
(Figure~\ref{fig:design}(a)):
\begin{itemize}[itemsep=1pt,topsep=3pt]
\item \emph{Green}, own capital above about CHF~455{,}100: every contractual payment is made,
and the capital still grows. With CHF~550{,}000 it ends at about
CHF~620{,}000, an effective return of $0.4\%$ a year, and can fund the
next programme, indefinitely if repeated unchanged
(Section~\ref{sec:standing}).
\item \emph{Orange}, own capital between about CHF~193{,}700 and CHF~455{,}100:
every contractual payment is made, and the gift uses up part of the capital. With
CHF~300{,}000 the capital ends at about CHF~185{,}000, an effective
return of $-1.7\%$ a year. Repeated unchanged, a programme that starts
with CHF~400{,}000 completes three orange runs and ends red in the
fourth (Section~\ref{sec:standing}).
\item \emph{Red}, own capital below about CHF~193{,}700, or 22\% of peak deposits:
the obligations outgrow the capital. With CHF~150{,}000 the pool holds
less than the deposits it owes from year 13 and cannot meet the
payments due from year 19: the first 1900 participants are paid in
full, while the roughly 100 who joined from year 15 on bear a
deficit of about CHF~76{,}000 at $t_\star$, interest at the market rate
included.
\end{itemize}
The full-funding rule~\eqref{eq:full-funding} asks for about
CHF~194{,}200, just above the red threshold, if the uptake is as
planned. Each participant costs the sponsor $g\approx$ CHF~114 at entry,
so that, by~\eqref{eq:gN}, $gN\approx$ CHF~228{,}500 covers any uptake by the 2000 members (Table~\ref{tab:paths}). With
CHF~120 each, the sum of the premium payments, or CHF~240{,}000 in
total, it also covers every path of non-negative market returns
(Corollary~\ref{cor:premium}).
Nor does a sponsor with only CHF~150{,}000 have to end red: with the
ledger of Section~\ref{sec:fullfunding} it stops admissions in year 11,
after about 1500 participants, and pays all of them in full. A sponsor could also run a
standing programme: with 50 new savers every year, 200 are active from
year 3 on, and CHF~300{,}000 pays for it indefinitely,
by~\eqref{eq:endowment}. The time-limited programme reaches its
2000 savers with less, because it spends its capital rather than only
the income. The fixed premium
makes the cost nearly independent of the interest level: $g$ is CHF~120
at $i=0$ and CHF~106 at $i=5\%$. With a guaranteed rate of $5\%$, it
would be CHF~200 and zero, and the sponsor would bear the risk: at
$i=1\%$ instead of $2\%$, the requirement rises to about
CHF~287{,}000, and a sponsor who plans with $i=3\%$ while the market
yields $2\%$ sets aside only about CHF~117{,}000. Table~\ref{tab:hidden}
shows what follows from too little own capital: new deposits hide the
shortfall for 6 to 15 years, and the longer it stays hidden, the more
participants bear it. Staggering
admission lowers both thresholds (Figure~\ref{fig:design}(b)): with
$n=0.3$ they fall to about CHF~172{,}000 and CHF~288{,}000, because the
spread is paid later and the sponsor's own capital earns for longer; most
of the second decrease is due to the length of the run, 46 instead of 28
years. A
detailed design study, including administration costs and early
withdrawal, is left to future work.

\subsection{Variants and existing arrangements}
\label{sec:app-surplus}
\emph{Further philanthropic variants.} The results of
Section~\ref{sec:deficit} also cover variants that we have not found
practised in this form. A foundation could pay a premium on students'
savings over the years of study, or a municipality on young residents'
savings for a first home or a business; both would be direct
applications. A cooperative bank could pay its members the market rate
while a sponsor pays the premium $r-i$, so that the sponsor's own capital
has to cover only the gift. A sponsor could also fund prizes instead of a
fixed premium, as in prize-linked savings \citep{cole2022gambling}, or
top up the rate on deposits lent to local projects; the capital needed is
then the present value of the promised payments net of the return on the
deposits (Section~\ref{sec:scope}).

\emph{Existing sponsored savings.} Table~\ref{tab:demarcation} states for
a number of examples how far the model applies. Swiss banking law does
not treat deposits of employees with their employer as deposits from the
public \citep{bankv2014}, so an employer could run the design as a staff
savings programme; existing staff conditions, such as those of Migros
Bank, are variable rates that the bank may change or withdraw at any time
\citep{migrosbank2026}. The UK's Help to Save pays a government bonus of
50p for every pound saved, after two and after four years, on deposits of
up to \pounds 50 a month \citep{hmt2026hts}. The fixed bonuses fit the
general form of Proposition~\ref{prop:deficit}, but monthly instalments
and withdrawals at any time \citep{govuk2026hts} rule out the closed
forms. German employers' contributions to their employees' savings
contracts \citep{bmf2024vermbg} share the transfer but involve no pooled
capital; grants and endowments share the funding logic but have no
deposits.

\emph{Other pooled arrangements.} Fixed-rate deposits share the model's
contract, but banks ordinarily operate with $r<i$, which
Proposition~\ref{prop:deficit} makes green. Obligations without
sufficient capital end red, as documented for the certificates of deposit
of the Stanford International Bank \citep{secoig2010}; comparing the
stated own capital with $K^{\mathrm{req}}_{t_\star}$
from~\eqref{eq:Kreq} screens the terms of such contracts, although it
does not detect fraud \citep{barlevy2025ponzi,BoylePeng2025}. In rotating
savings and credit associations (ROSCAs) \citep{zambrano2023rosca},
pass-through lending platforms \citep{freedmanjin2011} and funds with
lock-ups \citep{sec1993interval,kagb255}, payouts follow realized returns
or nobody holds residual capital, so that only the population layer
applies, with re-entry for ROSCAs \citep{gugerty2007}. Pay-as-you-go
social security shares the delayed redemption and, when large cohorts
retire, the post-peak squeeze, and its implicit return is the growth of
population and real wages \citep{samuelson1958,aaron1966}; but it has no
bounded pool and no end, and the state holds little capital and can
change the terms. Funded pensions that owe a minimum interest rate fit
the general form of Proposition~\ref{prop:deficit}, with the full-funding
rule corresponding to a coverage ratio of at least 100\% when the
liabilities are the members' account balances.

\section{Conclusion}
\label{sec:conclusion}

This paper asked how a sponsor who pays the members of a bounded group
more than the market return, and so loses money on every deposit, can
pay every participant in full and still prosper. The answer
holds for any recruitment path, logistic or not
(Section~\ref{sec:deficit}): the
deposits earn the market return and are repaid at par, so that only the
spread $r-i$ has to be funded, and the discounted capital is the own
capital less the initially required capital,
$v^tK_t=K_0^{\mathrm{pro}}-K_t^{\mathrm{req}}$. A payout rate above the
market return thus does not by itself imply insolvency, but it requires
own capital: the comparison of $r$ with $i$ decides whether own capital
is needed, the cash-flow trajectory how much.

The answer has two parts. \emph{Paying every participant in full is a
matter of capital.} The required capital
$K_{t_\star}^{\mathrm{req}}$ separates the red from the orange outcome,
and it never exceeds $gN$, a fixed amount $g$ for each of $N$
participants, whatever the uptake (Corollaries~\ref{cor:fullfunding}
and~\ref{cor:thresholds}). \emph{Above this capital, prospering is a matter of time.}
Each deposit costs the sponsor the spread only while it is held, and the
bounded group limits the total, whereas the own capital keeps earning.
Sooner or later, it therefore exceeds its initial
amount~\eqref{eq:recovery}, although it always stays below what it would
have been without the gift. From the green threshold on, one run is long
enough~\eqref{eq:green}, so that it can be repeated indefinitely. The
capital needed, whether to pay everyone or to have the capital back by a
given date, depends little on the recruitment path
(Table~\ref{tab:paths}).

A standing programme can continue indefinitely if the own capital serves
as an endowment (Section~\ref{sec:standing}). If the sponsor
fixes the premium rather than the rate, the sum of the premium payments
is enough to pay every participant for every path of non-negative market
returns as well (Corollary~\ref{cor:premium}). 

Below the required capital, new deposits hide the shortfall: in the
design with own capital of CHF~150{,}000, the pool holds less than it owes from year
13 on, but misses the first payment only in year 19. The warning sign is
uncovered deposits, not a lack of cash. A sponsor who sets $g$ aside for
each participant at entry, and stops admissions when the capital is used
up, avoids this outcome with any amount of own capital
(Section~\ref{sec:fullfunding}). The loss falls on the last
participants, while the earlier ones are paid in full: Ponzi-type collapse is one possible
outcome of the model, not a defining assumption. In the green and orange
outcomes, the arrangement is a voluntary transfer of surplus from the
sponsor to the participants.

How long a run lasts, and when the deposits held peak, depends on how the participants enter. For a bounded pool with logistic recruitment and a
fixed lock-up period, the active population is a logistic inflow minus a
delayed copy of itself~\eqref{eq:prop-active-pop}, the quasi-logistic
trajectory that gives the model its name. It leads to closed forms for
the peak time~\eqref{QLtNpeak}, the stopping
time~\eqref{eq:t-star-discrete} and the capital~\eqref{eq:K-disc} in
discrete time and, through Gauss hypergeometric
functions~\eqref{eq:K-cont}, in continuous time, and
Theorem~\ref{thm:Stlimit} shows that the discrete solution converges to
the continuous one as the time step shrinks.

\paragraph{Prospective application and demarcations}
The framework suggests new routes to philanthropy
(Section~\ref{sec:applications}). In the sponsored savings design of
Section~\ref{sec:app-design}, whose contract is the model's own, each
participant costs the sponsor about 11\% of the deposit, and the own
capital that separates the green, orange and red outcomes is known
before launch. The design is a proposal: whether it creates new savings
or mainly attracts existing ones, and how it fits banking and tax law,
remains to be examined. Existing sponsored savings and pooled
arrangements correspond only in part, and
calibrating these correspondences to data is left to future work.

\paragraph{Limitations and extensions}
The closed forms rest on a small number of simplifying assumptions, each
of which also marks a natural direction for future work; the conditions
of Section~\ref{sec:deficit} need fewer of them:
\begin{itemize}
\setlength{\itemsep}{2pt}
\item \emph{A common, deterministic cohort lifetime.} Every cohort
shares the same lock-up period $T$; a renewal-equation formulation with
a general residence-time distribution, or heterogeneous and stochastic
holding periods, would relax this assumption while preserving the
delayed-exit mechanism of~\eqref{eq:prop-active-pop}; in funds with
lock-ups, for instance, $T$ is a minimum rather than a fixed holding
period.
\item \emph{Single entry, bullet principal and scheduled redemption.}
Each participation enters once, receives its principal as a bullet at
$T$ and leaves only at $T$; repeated participation by one person is
covered by counting participations (Section~\ref{sec:econ-mech}).
Re-entry that responds to the scheme's course (as in rotating savings
and credit associations or rolled-over deposits), amortising principal
and changes of contract terms after the fact lie outside the present
model. Early withdrawal is harmless at par for a fully funded pool
(Section~\ref{sec:scope}); a rush of withdrawals from a pool in
deficit is not modelled.
\item \emph{Equal deposits and a constant market return.} The closed
forms assume the same principal $I_0$ for everyone and a constant $i$.
Sections~\ref{sec:premium} and~\ref{sec:scope} relax both. For a
guaranteed rate or risky assets, stochastic market returns, and the
probability of a red outcome they imply, are the most important next
step towards applications.
\item \emph{Deterministic recruitment.} Cumulative participation
follows the deterministic logistic law~\eqref{eq:logistic-sol};
carrying capacities that change over time (for instance, through
changes in eligibility), stochastic recruitment, and
additional participant classes would capture more realistic enrolment
dynamics. Since $N_t$, $K_t$ and $G_t$ are linear in the cohorts $B_t$,
the deterministic model gives their expected values if the cohorts are
random with means $B_t$. The amount $g$ per participant covers any
uptake, but the thresholds of Corollary~\ref{cor:thresholds} depend on
the path.
\item \emph{An operational stopping rule.} The threshold $N_\star$
defining $t_\star$ is a practical approximation rather than an
endogenous extinction time; endogenous payout or termination policies
could replace it. It hardly affects the required capital, but it does
affect the green threshold, because it sets the date of the balance: with
$N_\star=0.1$ or $5$ instead of $0.99$, this threshold is about CHF~404{,}700
or 491{,}700 in the design of Section~\ref{sec:app-design}.
\end{itemize}
Such extensions would make the model more suitable for empirical
calibration while retaining its central insight: a fixed premium over
the market return is a gift whose cost can be calculated, funded and
limited in advance.

\section*{Acknowledgements}
\addcontentsline{toc}{section}{Acknowledgements}

The author wishes to thank Delfim F. M. Torres and M\'{a}rcia Lemos-Silva
(Department of Mathematics, University of Aveiro), as well as Sandra Vaz
(Center of Mathematics and Applications, University of Beira Interior,
CMA-UBI), for an encouraging discussion.

\section*{Declaration of Generative AI and AI-assisted technologies in the writing process}
\addcontentsline{toc}{section}{Declaration of Generative AI and AI-assisted technologies in the writing process}
During the preparation of this work the author used Claude (Anthropic)
as an assistant throughout: to improve the language and structure of
the manuscript; to assist with the mathematical derivations and check
them symbolically and numerically; to assist with the code for the
figures; to draft parts of the text in most sections; and to propose
real-world instances and related literature and check them against their
sources. The author
reviewed and edited the content as needed, verified
all technical content and references, and takes full responsibility for
the content of the publication.


\appendix
\setcounter{table}{0} 

\section{Summary of model parameters and variables}
\label{app:table1}

\begin{table}[h]
\centering
\caption{Summary of model parameters and variables.}
\label{tab:notation}
\resizebox{\linewidth}{!}{%
\begin{tabular}{ll}
\toprule
\multicolumn{2}{l}{\textit{Model parameters (exogenous; rates per period)}} \\
\midrule
$K_0^{\mathrm{pro}}$    & Promoter's own initial capital \\
$I_0$                   & Initial deposit size per investor \\
$N$                     & Total addressable population (carrying capacity) \\
$N_0$                   & Initial number of investors at $t=0$ \\
$n$                     & Intrinsic population growth rate \\
$r$                     & Payout rate to active investors \\
$i$                     & Market return rate earned on capital \\
$\rho=r-i$              & Premium over the market return \\
$T$                     & Fixed lock-up / holding period \\
$N_\star$               & Threshold defining the stopping time \\
$\Delta t$              & Discrete time step ($\Delta t=1$: base model) \\
\midrule
\multicolumn{2}{l}{\textit{Model variables (endogenous)}} \\
\midrule
$K_0=K_0^{\mathrm{pro}}+I_0N_0$        & Total initial capital \\
$K(t)$, $K_t$                          & Capital stock (continuous / discrete) \\
$S(t)$, $S_t$                          & Auxiliary function in the closed-form capital solution \\
$N^{\mathrm{in}}(t)$, $N_t^{\mathrm{in}}$   & Cumulative population of entered investors \\
$N^{\mathrm{out}}(t)$           & Cumulative population of exited investors \\
$B_t$                                  & Cohort entering at time $t$ \\
$N(t)$, $N_t$                          & Active population \\
$t_{N,\mathrm{peak}}$           & Time of maximum active population \\
$t_\star$                                 & Stopping time, $N(t_\star)=N_\star$ \\
\midrule
\multicolumn{2}{l}{\textit{Solvency quantities (Section~\ref{sec:deficit})}} \\
\midrule
$v=(1+i)^{-1}$          & Discount factor \\
$a_m=(1-v^m)/i$         & Annuity factor for $m$ periods \\
$g=(r-i)I_0a_T$         & Gift to one participant, valued at entry \\
$G_t$                   & Gift to all participants up to $t$, present value \\
$K_t^{\mathrm{req}}$    & Initially required capital for horizon $t$ \\
\midrule
\multicolumn{2}{l}{\textit{Auxiliary constants and functions}} \\
\midrule
$a=\frac{N_0}{N-N_0}$   & Logistic shape constant \\

$\lambda=1-\frac{i}{n}$ & Hypergeometric parameter \\
$\mu(t)=-a\,e^{nt}$     & Argument of the hypergeometric function \\
$\Phi_m(t)$, $m=1,2$    & Hypergeometric auxiliary function \\

\bottomrule
\end{tabular}%
}
\end{table}

\section{Derivation of the analytic continuous-time solution for the capital}
\label{app:cont-formulas}

The continuous-time analogue of the discrete-time recursion \eqref{eq:K-rec} is given by the ordinary differential equation (ODE) \eqref{eq:dotK-cont}. By direct integration, we derive an explicit solution in terms of the hypergeometric function. As a consistency check, this solution must numerically agree with the solution of the discrete-time model in the limit \(\Delta t \to 0\).

\paragraph{General technique}
Consider an ODE of the form
\[ \dot{K}(t)=iK(t)+I(t), \]
 where \(I(t)\) denotes the inhomogeneous term. Multiplying with an integrating-factor, this is rewritten as
\[ \frac{d}{dt}\!\left(K(t)e^{-it}\right) = I(t)e^{-it}. \]
For the equations arising below, the integration of the right-hand side reduces to evaluating
\[ \Phi_m(t) := \int_0^t \frac{e^{(n-i)\tau}} {\bigl(1+a e^{n\tau}\bigr)^m} \,d\tau, \qquad m\in\{1,2\}, \]
and a time-shifted variant. Using the standard Euler integral representation of the Gauss hypergeometric function \({}_2F_1\) \citep{dlmf15}, one obtains
\begin{equation} \begin{aligned}
\Phi_m(t) &= \frac{1}{n-i} \Bigl[ e^{(n-i)t} \,{}_2F_1\!\left(m,\lambda;1+\lambda;\mu(t)\right) \\
&\qquad\qquad - {}_2F_1\!\left(m,\lambda;1+\lambda;\mu(0)\right) \Bigr],
\end{aligned} \end{equation}
where
\[ \lambda = 1-\frac{i}{n}, \qquad \mu(t) = -a e^{nt}. \]
We shall use the notation \(\Phi_m\) throughout.

Moreover, the change of variables \(u=\tau-T\) shows that the corresponding shifted integral can be expressed in terms of \(\Phi_m\):
\[ \Phi_m(t;T) := \int_T^t \frac{e^{n(\tau-T)}} {\bigl(1+a e^{n(\tau-T)}\bigr)^m} \, e^{-i\tau}  \,d\tau. \]
Then \begin{equation} \Phi_m(t;T) = e^{-iT}\Phi_m(t-T). \end{equation}

\paragraph{Particular integrations}
For the population dynamics, we employ the quasi-logistic model given by \eqref{eq:logistic-sol-cont1}--\eqref{eq:logistic-sol-dot3}. Each cohort enters the scheme, remains invested for a fixed lock-up period \(T\), and subsequently redeems its principal. This gives rise to a hybrid capital trajectory consisting of continuous growth punctuated by a jump at \(t=T\). Applying the general technique described above to \eqref{eq:dotK-cont},
\[ \dot{K}(t)-iK(t) = I_0\Bigl( \dot{N}^{\mathrm{in}}(t) -rN(t) -\dot{N}^{\mathrm{out}}(t) \Bigr), \]
we obtain the following contributions from deposits (\(D\)), profit payments (\(P\)), and withdrawals (\(W\)) in the two relevant time regimes.

\emph{Pre-lockup regime $0\le t<T$:} (no withdrawals)
\begin{equation}\begin{aligned}
D_{<}(t)&=I_0 \int_0^t e^{-i\tau}\dot{N}^{\text{in}}(\tau)d\tau=I_0N_0(1+a)n\Phi_2(t)\\
P_{<}(t)&=rI_0 \int_0^t e^{-i\tau}N^{\text{in}}(\tau)d\tau=I_0N_0(1+a)r\Phi_1(t)\\
W_{<}(t)&=0.
\end{aligned}\end{equation}
Hence, $K_{<}(t) =e^{it} \left[ K_0+D_{<}(t)-P_{<}(t)\right]$ yields
\begin{equation}\begin{aligned}
K_{<}(t)&=e^{it} \Bigg[ K_0+I_0 N_0  (1+a) \Big( n\Phi_2(t)-r\Phi_1(t) \Big)  \Bigg].
\label{eq:K-cont-lowerT}
\end{aligned}\end{equation}

\emph{Jump at $t=T$} At the lock-up date \(t=T\), the initial cohort of size \(N_0\) receives its final profit payment, redeems its principal \(I_0\), and exits the scheme. Consequently, the capital process exhibits a downward jump,
\begin{equation}\begin{aligned}
K(T)&=K_{<}(T)-I_0N_0\\
&=e^{iT} \Bigg[ K_0+I_0 N_0  (1+a) \Big( n\Phi_2(T)-r\Phi_1(T) \Big)  \Bigg]\\
&\quad -I_0N_0.
\label{eq:KT}
\end{aligned}\end{equation}

\emph{Post-lockup regime $t\ge T$:} (with withdrawals)
\begin{equation}\begin{aligned}
D_{>}(t)&=I_0 \int_T^t \dot{N}^{\text{in}}(\tau)\,e^{-i\tau}d\tau\\
	&=I_0N_0(1+a)n\left(\Phi_2(t)-\Phi_2(T)\right) \\
P_{>}(t)&=rI_0 \int_T^t \big( N^{\text{in}}(\tau)-N^{\text{out}}(\tau) \big) \,e^{-i\tau}d\tau\\
	&=I_0N_0(1+a)r\left(\Phi_1(t)-\Phi_1(T)-\Phi_1(t;T)\right) \\
W_{>}(t)&=I_0 \int_T^t \dot{N}^{\text{in}}(\tau-T)\,e^{-i\tau}d\tau\\
	&=I_0N_0(1+a)n \Phi_2(t;T)
\end{aligned}\end{equation}
For the capital $K_{>}(t)$$\,=\,$$e^{it} [ K(T)e^{-iT}$$+D_{>}(t)$$-P_{>}(t)$ $-W_{>}(t)]$ one thus finds
\begin{equation}\begin{aligned}
K_{>}(t)&=e^{it} \Big\{ K(T)e^{-iT}+I_0N_0(1+a)\times \\
&\Big[
	n\left( \Phi_2(t)-\Phi_2(T) -e^{-iT}\Phi_2(t-T) \right)\\
&	- r\left( \Phi_1(t)-\Phi_1(T) -e^{-iT}\Phi_1(t-T) \right)
   \Big] \Big\}.
\end{aligned}\end{equation}
Inserting expression \eqref{eq:KT} and introducing definition \eqref{eq:S-cont}, this becomes
\begin{equation}\begin{aligned}
K_{>}(t)&=e^{it} \Big\{ K_0+I_0N_0 \Big( S(t)\\
& -\big[ 1+S(t-T) \big] e^{-iT} \Big) \Big\}.
\label{eq:K-cont-greaterT}
\end{aligned}\end{equation}
Unifying equations \eqref{eq:K-cont-lowerT} and \eqref{eq:K-cont-greaterT} by means of the indicator function, we arrive at the solution \eqref{eq:K-cont}.

 \section{Continuous-time limit of the summation $S_t$} \label{app:Stlimit} 

\begin{proof}[Proof of Theorem~\ref{thm:Stlimit}] The generalization of $S_t$ on the natural number time grid to  $S_s^{(\Delta t)}$ with real time steps was given in equation \eqref{eq:S-disc-dt}. Substituting expressions \eqref{eq:sigmaDelta} and \eqref{eq:nDelta} into it yields
\begin{equation} \begin{aligned}
S_M^{(\Delta t)} &= \frac{1} {\bigl(1-\frac{N_0}{N}\bigr)(1+n\Delta t)} \sum_{k=1}^{M} \left( \frac{1+n\Delta t} {1+i\Delta t} \right)^k \\ &\quad\times \Bigg[ \frac{n\Delta t} {\bigl(1+a(1+n\Delta t)^{k-1}\bigr) \bigl(1+a(1+n\Delta t)^k\bigr)} \\ &\qquad - \frac{r\Delta t} {1+a(1+n\Delta t)^{k-1}} \Bigg]. \end{aligned}
\label{eq:split-sum}
\end{equation}
Define \[ t_k=k\Delta t . \] Since \[ (1+\alpha\Delta t)^{t_k/\Delta t} \longrightarrow e^{\alpha t_k} \qquad (\Delta t\to0), \] uniformly on bounded intervals, we have \[ (1+n\Delta t)^k = e^{nt_k}+O(\Delta t), \] and \[ \left( \frac{1+n\Delta t} {1+i\Delta t} \right)^k = e^{(n-i)t_k} +O(\Delta t). \]
Consequently, \[ \frac{1} {1+a(1+n\Delta t)^k} = \frac{1} {1+ae^{nt_k}} +O(\Delta t), \]
uniformly for \(0\le t_k\le t\). Applying these asymptotic relations to \eqref{eq:split-sum} gives
\begin{equation} \begin{aligned}
S_M^{(\Delta t)} &= \frac{1} {1-\frac{N_0}{N}} \sum_{k=1}^{M} e^{(n-i)t_k} \\ &\quad\times \Bigg[ \frac{n} {(1+ae^{nt_k})^2} - \frac{r} {1+ae^{nt_k}} \Bigg] \Delta t + O(\Delta t). \end{aligned} \label{eq:Riemann-form}
\end{equation}
With \(M=\lfloor t/\Delta t\rfloor\), \(M\Delta t\to t\), and the accumulated error tends to zero as \(\Delta t\to0\). The function \[ f(\tau) = e^{(n-i)\tau} \left[ \frac{n} {(1+ae^{n\tau})^2} - \frac{r} {1+ae^{n\tau}} \right] \] is continuous on \([0,t]\). Therefore the sum in \eqref{eq:Riemann-form} is a Riemann sum and converges to
\begin{equation} \begin{aligned}
\lim_{\Delta t\to0} S_M^{(\Delta t)} &= \frac{1} {1-\frac{N_0}{N}} \int_0^t f(\tau)\,d\tau . \end{aligned} \label{eq:limit-integral} \end{equation}
Using the definition of the functions \(\Phi_m\) introduced in \ref{app:cont-formulas}, \[ \Phi_m(t) = \int_0^t \frac{e^{(n-i)\tau}} {(1+ae^{n\tau})^m} \,d\tau, \qquad m=1,2, \] the right-hand side of \eqref{eq:limit-integral} becomes \[ \frac{1} {1-\frac{N_0}{N}} \Bigl( n\Phi_2(t)-r\Phi_1(t) \Bigr). \] This is identical to definition \eqref{eq:S-cont} and thus proves Theorem~\ref{thm:Stlimit}. \end{proof}

\newpage
\section*{Table of Contents} \label{app:tableofcontents}
\tableofcontents

\end{document}